\documentclass[12pt,a4paper,reqno]{amsart}
\usepackage[T1]{fontenc}
\usepackage{lmodern,amssymb}
\usepackage[width=160mm,height=250mm,centering,headsep=6mm]{geometry}
\usepackage{microtype,xcolor}
\usepackage{hyperref}
\definecolor{linkblue}{RGB}{25,55,95}
\hypersetup{colorlinks,linkcolor=linkblue,citecolor=linkblue,urlcolor=black,
  bookmarksnumbered,bookmarksopen,bookmarksopenlevel=1,
  pdftitle={Isochronous level curves of the torsion function and Yudovich's ellipse conjecture},
  pdfsubject={Steady Euler flows of constant vorticity in bounded convex planar domains},
  pdfkeywords={Torsion function, ellipse, isochronous flow, steady Euler equations, analytic continuation}}
\allowdisplaybreaks[1]
\numberwithin{equation}{section}
\newtheorem{theorem}{Theorem}[section]
\newtheorem{proposition}[theorem]{Proposition}
\newtheorem{lemma}[theorem]{Lemma}
\newtheorem{remark}[theorem]{Remark}
\newcommand{\step}[1]{\textit{#1.}\enspace\ignorespaces}
\newcommand{\skiptoglobal}{\hyperref[proper]{Section~\ref*{proper} on page~\pageref*{proper}}}
\newcommand{\A}{\mathcal A}
\newcommand{\dS}{\mathrm d s}
\newcommand{\R}{\mathbb{R}}
\newcommand{\C}{\mathbb{C}}

\newcommand{\T}{\mathbb{T}}
\newcommand{\dd}{\mathrm{d}}
\newcommand{\dA}{\dd A}
\newcommand{\dV}{\dd V}
\newcommand{\dc}{\dd^c}
\newcommand{\eps}{\varepsilon}
\newcommand{\pbar}{\partial_{\bar s}}
\newcommand{\der}{\partial_s}

\DeclareMathOperator{\re}{Re}
\DeclareMathOperator{\im}{Im}
\DeclareMathOperator{\supp}{supp}

\begin{document}
\title[]{Rigidity of isochronous flows of constant vorticity in the plane}

\author{Qinfeng Li}
\address{School of Mathematics, Hunan University, Changsha, P.R. China.}
\email[Qinfeng Li]{liqinfeng1989@gmail.com}

\author{Juncheng Wei}
\address{Department of Mathematics, Chinese University of Hong Kong, Shatin, Hong Kong}
\email[Juncheng Wei]{wei@math.cuhk.edu.hk}

\author{Huan Xu}
\address{Department of Mathematics, Faculty of Science, University of Macau, Taipa, Macao.}
\email[Huan Xu]{hzx0016@auburn.edu}

\author{Weicheng Zhan}
\address{School of Mathematical Sciences, Xiamen University, Xiamen 361005, P.R. China}
\email[Weicheng Zhan]{zhanweicheng@amss.ac.cn}

\subjclass{76B03,30B40}

\keywords{Rigidity, isochronous flows, torsion function.}

\begin{abstract}
In this paper, we consider the Dirichlet torsion function of a bounded planar domain. This corresponds to the incompressible Euler flow of constant vorticity in the domain subject to the slip boundary condition. We prove that if the time a fluid particle takes to traverse every streamline is constant, then the domain must be an ellipse. This answers a problem proposed by Yudovich \cite{Yudovich} in his study of the inherent instability of ideal fluid flows.
The proof uses the height (i.e., the level value) and a normalized flux as coordinates. We first use a signed area identity to rule out energy concentration at finite height, then reduce the isoperiodic condition to a boundary integral identity and extend the parametric equations of the level curves by a weighted variational method. To rule out possible multivaluedness arising in the extension, we prove that the average of the heights of the branches is a quadratic polynomial and, combining an integral identity for the truncated square function with the harmonic expansion in the exterior domain, prove that the covering number of the projection is one.
\end{abstract}
\maketitle

\section{Introduction}\label{intro}

Let $\Omega\subset\R^2$ be a bounded domain and let $w\in
C^2(\Omega)\cap C(\overline\Omega)$ solve the torsion problem
\begin{equation}\label{torsion}
 \begin{cases}
-\Delta w=1 & \text{in }\Omega,\\
w=0 & \text{on }\partial\Omega.
 \end{cases}
\end{equation}
Set $M_0=\max_{\overline\Omega}w$. By the strong maximum principle, $w>0$ in $\Omega$. 
For each regular value $c\in(0,M_0)$, the level set $w^{-1}(c):=\{w=c\}$ is a finite disjoint union of simple closed curves. Its total period is defined by
\begin{equation}\label{periodw}
 T_w(c)=\int_{\{w=c\}}\frac{\dS}{|\nabla w|}.
\end{equation}

To see why we call $T_w(c)$ the total period, let $v=\nabla^\perp w=(-w_{x_2},w_{x_1})$. Then $v$ is divergence-free and has vorticity $\nabla\times v=\Delta w=-1$. Thus $v$, together with the pressure $-|v|^2/2-w$, solves the steady incompressible Euler equations. A particle on a component of $\{w=c\}$ travels along this curve with speed $|\nabla w|$. Thus, $T_w(c)$ is the sum of the times needed to go around each component once.

For the elliptic region $\dfrac{x_1^2}{a^2}+\dfrac{x_2^2}{b^2}\le 1$, its Dirichlet torsion function and the corresponding period are given, respectively, by
\begin{equation}\label{model}
 w(x)=\frac{a^2b^2}{2(a^2+b^2)}
 \left(1-\frac{x_1^2}{a^2}-\frac{x_2^2}{b^2}\right),\qquad
 T_w(c)=2\pi\frac{a^2+b^2}{ab}.
\end{equation}
Note that for $a\ne b$ the speed varies along each streamline, whereas the period is the same for all the closed streamlines.

\subsection{Main result}
In his study of the loss of smoothness and instability of ideal fluid flows, Yudovich~\cite{Yudovich} conjectured that the closed streamlines of an isochronous flow with constant vorticity must be concentric homothetic ellipses. In this paper, we provide an affirmative answer to Yudovich's conjecture.

\begin{theorem}\label{main}
Let $\Omega\subset\R^2$ be a bounded domain and let $w\in C^2(\Omega)\cap C(\overline\Omega)$ be the solution of \eqref{torsion}. If there exists a constant $T>0$ such that
\begin{equation}\label{isoperiod}
 T_w(c)=\int_{\{w=c\}}\frac{\dS}{|\nabla w|}=T
\qquad \text{for all regular values } 0<c<\max_{\overline\Omega}w,
\end{equation}
then $\Omega$ is an ellipse.
\end{theorem}

\begin{remark}\label{sequence}
It is worth noting that condition \eqref{isoperiod} can be weakened to require $T_w(c_j)=T$ along a sequence of regular values $c_j\uparrow\max_{\overline\Omega}w$. Moreover, the conclusion of Theorem \ref{main} remains valid if all regular closed streamlines have the same period.
\end{remark}

The converse of Theorem~\ref{main} follows immediately from \eqref{model}.

\subsection{Background and related results}
Steady Euler flows with constant vorticity arise naturally in the vanishing viscosity limit of the steady Navier--Stokes equations. Indeed, the Prandtl--Batchelor theory \cite{Batchelor,Prandtl} predicts that the inviscid vorticity is constant in a region filled with closed streamlines. If this constant is nonzero and the flow satisfies the slip boundary condition, the stream function is constant on each boundary component. If these constants agree, the normalized stream function solves \eqref{torsion}.

Isochronous flows, i.e., flows in which all regular closed streamlines have the same period, are of particular interest. Consider a family of nearby regular closed streamlines. 
For simplicity, suppose here that the corresponding level sets are connected.
On each of them, take as the angular variable $\vartheta$ the fraction of a period that has elapsed since the particle last crossed a fixed transversal. In these coordinates, the flow map reads
\[ 
(c,\vartheta)\longmapsto (c,\vartheta+t/T_w(c)). 
\] 
Differentiating the second component with respect to $c$, we get $-tT_w'(c)/T_w(c)^2$. Thus a variation of the period from one streamline to another gives rise to a shear which grows linearly in time. Koch's instability theorem in strong norms~\cite{Koch} applies when the Lagrangian flow map is not periodic in time. Isochronous flows are therefore among the steady flows left open by this criterion. For the relation between transport and instability, we refer to Morgulis, Shnirelman and Yudovich~\cite{MSY} and the survey paper \cite{DE}. See also Drivas, Elgindi and Jeong~\cite{DEJ} and the correction in the revised version for the twisting of Hamiltonian flows under perturbations.

From the point of view of elliptic equations, we have an overdetermined problem with an integral condition on each regular level. Indeed, by \eqref{periodw} and the coarea formula \cite{EG},
\[
 -\frac{\dd}{\dd c}|\{w>c\}|=T_w(c),\quad \text{ for every regular value } 0<c<M_0 .
\]
In the classical overdetermined problem of Serrin~\cite{Serrin} and Weinberger~\cite{Wein}, the constancy of the normal derivative on the boundary
implies that the domain is a ball. Henrot, Nitsch, Salani and Trombetti~\cite{HNST} characterized ellipsoids by the convexity of $\sqrt{M_0-w}$. In our problem, all that is prescribed by~\eqref{isoperiod} is how the area of $\{w>c\}$ varies with $c$. How can one recover the shape of $\{w>c\}$ from its area and the equation for $w$?

For a general planar Hamiltonian system, isochronicity is preserved under nonlinear area-preserving changes of variables. In fact, by the isochore Morse lemma of Colin de Verdi\`ere and Vey~\cite{CVV}, near a nondegenerate minimum one can choose area-preserving coordinates in which the Hamiltonian is radial. If the center is isochronous, the Hamiltonian in these coordinates is quadratic. See also Ma\~nosas and Villadelprat~\cite{MV} for area-preserving normalizations of planar centers. For instance, since $(x,y)\mapsto(x,y+x^2)$ preserves area, $x^2+(y+x^2)^2$ and $x^2+y^2$ have the same period. However, $\Delta(x^2+(y+x^2)^2)=4+4y+12x^2$ is no longer a constant. In Theorem~\ref{main}, the constant vorticity allows us to determine the stream function in the original Euclidean coordinates.

In the special case where $w$ is a polynomial, the conclusion also follows from a
result of Gavrilov~\cite{Gavrilov} on semiweighted homogeneous polynomials. To see this, assume that $w$ attains its maximum at the origin and set $u=M_0-w$. As we shall see in Section~\ref{area}, the isochronicity assumption implies that the minimum of $u$ at the origin is nondegenerate. If $\deg u=m>2$, the homogeneous part of degree $m$ is harmonic. In terms of the two independent complex variables $z=x_1+ix_2$ and $\zeta=x_1-ix_2$, it is of the form $az^m+\bar a\zeta^m$ with $a\ne0$. Its complex gradient vanishes only at the origin, which is the nondegeneracy condition in~\cite{Gavrilov}. For a general analytic solution there need not be a term of highest degree.

It is also natural to expand the period function at the center. Such expansions have been studied systematically by Buzzi, Carvalho and Gasull~\cite{BCG}. As pointed out by Drivas and Elgindi~\cite[p.~36]{DE}, preliminary computations at the center suggest that there might be another family of solutions.

Let us mention a simple difficulty with the first variation of the area. Perturb a positive definite quadratic form $u_2$ by adding $\varepsilon P_3$, where $P_3$ is a homogeneous harmonic polynomial of degree three. For any fixed small $h>0$, consider the component of $\{u_2+\varepsilon P_3<h\}$ containing the origin. The change of variables $x\mapsto-x$ replaces $\varepsilon$ by $-\varepsilon$. Thus the area of this component is even in $\varepsilon$. Since the regular level curve depends smoothly on $\varepsilon$, the first variation of the area at $\varepsilon=0$ vanishes for every such $P_3$. In the proof below we shall use the area identity on a whole interval of levels.

\subsection{Outline of the proof}\label{outline}
Under~\eqref{isoperiod}, $w$ has a unique critical point and every intermediate level set is a regular simple closed curve (see Section~\ref{area}).
Without loss of generality, assume that the unique maximum point of $w$ is the origin. Set $u=M_0-w$. Then $\Delta u=1$ in $\Omega$, $u(0)=0$ and $u=M_0$ on $\partial\Omega$. Suppose for the moment that $u$ can be extended to a nonnegative solution $U$ of $\Delta U=1$ in the whole plane. Since $U\ge0$, the average of $\big|U-|x|^2/4\big|$ over $B_R$ is at most of order $R^2$. Applying the interior estimates to the harmonic function $U-|x|^2/4$, we get $D^3U=0$ by letting $R$ tend to infinity. The boundary condition on $w$ then determines $\Omega$ as a sublevel set of a quadratic polynomial.

There are two difficulties in carrying out this argument. A level curve may degenerate at a finite level. Moreover, even if we can continue the parametrized curves indefinitely, two of them may pass through the same point, in which case we would have two values of $u$ at this point.

To deal with the first difficulty, we use the flux of $\nabla u$ to parametrize the level curves. It follows from~\eqref{isoperiod} and $\Delta u=1$ that
\[
 |\{u<h\}|=\int_{\{u=h\}}|\nabla u|\,\dS=Th
 \qquad(0<h<M_0).
\]
Thus, if we take $\dd\theta=|\nabla u|\,\dS/h$ on $\{u=h\}$, the parameter $\theta$ varies on the same circle of length $T$ for all $h$. Denote by $Z(h,\theta)$ the corresponding point on $\{u=h\}$. The advantage of this choice of $\theta$ is that the equations for $Z$ (see~\eqref{system}) still make sense when $Z_\theta=0$.

Suppose that the maximal height $h_*$ up to which we can continue $Z$ is finite. The first issue is whether $Z_\theta(h,\cdot)$ converges strongly in $L^2$ as $h\uparrow h_*$. Denote by $E$ the possible loss of energy in the weak limit of $Z_\theta$. Consider the closed curve obtained by subtracting the limiting curve from $Z(h,\cdot)$ pointwise. Differentiating its signed area, we find that the ratio of this area to $\log(h_*/h)$ tends to $-E$. On the other hand, integrating along characteristics, we find that the absolute value of the limit is at most $E/2$. Hence $E=0$. We then differentiate the period identity successively to derive estimates for the derivatives of all orders.

These estimates show that $Z$ is smooth up to the limiting circle $h=h_*$. To continue $Z$ across this circle, we write $h=|Z|^2/4+\re F$, where the imaginary part of $F$ is a harmonic conjugate of its real part. The differentials of $Z$ and $F$ cannot vanish simultaneously. Thus $F$ serves as a local coordinate wherever $\dd Z=0$. We first extend the pair $(Z,F)$ smoothly and then correct the extension by a weighted variational argument so that both components satisfy the Cauchy--Riemann equations.

The key point is to estimate the same double integral in two different ways.
Applying Stokes' formula twice, we obtain, on the inner boundary, a period integral depending on a complex parameter. The isochronicity assumption implies that this integral is constant. On the other hand, using the equation satisfied by a minimizer near the diagonal, we can recover from the double integral a weighted integral of the square of the error in the Cauchy--Riemann equations, up to lower order terms. Here we make use of polarization and the reproducing property in the construction of local Bergman kernels~\cite{BBS,HS}. A weighted integration by parts~\cite{HormL,HLSZ} takes care of the inner boundary. At the other end we allow the height to vary with the weight parameter in such a way that the derivative of the minimum energy has an integrable upper bound. Passing to the limit in the variational problem now gives a continuation of $Z$ beyond $h_*$, contrary to the maximality of $h_*$. Thus $h_*=\infty$.

It remains to show that the continued level curves define a single-valued function $U$ on the plane.
By means of a logarithmic cut-off function and the area formula we show that the projection $Z$ is proper. Hence any point in the plane has the same finite number of preimages, counted with multiplicity. The average of the heights of these preimages is a nonnegative solution of the Poisson equation in the whole plane and is therefore a quadratic polynomial. To compare the heights with their average, we apply the function $t\mapsto(s-t)_+^2$ to each of them and to the average. The integral of the resulting difference can be computed explicitly from the distribution of the heights. We then show that the terms of linear and quadratic growth are absent from the harmonic expansion of the differences at infinity. This forces the integral to vanish. Consequently, the heights over any given point are all equal. Since there is only one point of height zero and the projection is regular there, the degree of $Z$ is one.

\subsection{Organization of the paper}
In Section~\ref{param} we derive the area and flux identities and use them to parametrize the level curves by a map $Z$. In Section~\ref{smooth} we prove that $Z$ is smooth up to any finite limiting height and reduce the continuation of $Z$ across the limiting circle to Lemma~\ref{collar}.

Sections~\ref{variation}--\ref{cross} are devoted to the proof of this lemma. We formulate a variational problem in Section~\ref{variation}. In Section~\ref{uppersec}, we use the constancy of the period to obtain an upper bound for a double integral. In Section~\ref{central}, we use the variational equation to identify the leading term of the same integral near the diagonal. We complete the continuation argument in Section~\ref{cross}.

On a first reading, one may take Lemma~\ref{collar} for granted and go directly from Section~\ref{endfinite} to Section \ref{proper}.
In Section~\ref{proper}, we prove that $Z$ is proper and describe the covering near infinity. Finally, we show that $Z$ is one-to-one and conclude the proof of Theorem~\ref{main} in Section~\ref{global}.

\section{Parametrization of the level curves by height and flux}\label{param}

\subsection{Level sets, area and flux}\label{area}

Recall that the torsion function $w$ of a bounded convex planar domain $\Omega$ has a unique critical point, at which it attains its maximum $M_0$. For each
$0<c<M_0$, the set $\{w>c\}$ is convex and compactly contained in $\Omega$, and its boundary $\{w=c\}$ is a regular simple closed curve. These facts follow from
Makar-Limanov's concavity theorem for $\sqrt{w}$~\cite{ML} and the analyticity of $w$ in $\Omega$.

For a general domain, we shall prove the uniqueness of the critical point and the connectedness of the level sets under either hypothesis of Remark~\ref{sequence}. This suffices since~\eqref{isoperiod} implies the sequence condition by Sard's theorem. In both cases, there are regular values $c_j\uparrow M_0$ such that the periods of the individual components of $\{w=c_j\}$ are uniformly bounded.

We shall use the following observation twice. Near any critical point $p$, we have $|v(x)|\le L|x-p|$. Thus, by Gronwall's inequality, any closed streamline of period at most $P$ passing through a point $x$ sufficiently close to $p$ stays within distance $e^{LP}|x-p|$ of $p$.

We first show that every maximum point of $w$ is nondegenerate. Otherwise, since $\Delta w=-1$, in suitable coordinates centered at such a point we have
\[
 M_0-w(x)=\tfrac12 x_1^2+O(|x|^3),\qquad w_{x_1}(x)=-x_1+O(|x|^2).
\]
Set $r_j=\sqrt{2(M_0-c_j)}$. For large $j$, the level $\{w=c_j\}$ meets the positive $x_1$-axis at distance $r_j+O(r_j^2)$ from the origin. By the preceding observation, $|x|=O(r_j)$ on the entire component through this point. At a point where $x_2$ is maximal on this curve, $\dot x_2=w_{x_1}=0$. Hence $x_1=O(r_j^2)$ and $r_j^2/2=M_0-w=O(r_j^3)$, a contradiction.

The maximum points $p_1,\ldots,p_m$ are therefore isolated and, by compactness, finite in number. Near $p_k$, Taylor's formula with integral remainder gives
\[
 M_0-w(x)=(x-p_k)^{\mathsf T}B_k(x)(x-p_k)=|y|^2,\qquad
 y=B_k(x)^{1/2}(x-p_k),
\]
where $B_k$ is symmetric and positive definite. Since $w+|x|^2/4$ is harmonic, $B_k$ is real analytic, and $y$ gives local analytic coordinates. For $c$ close to $M_0$, compactness ensures that $\{w=c\}$ lies in these coordinate neighborhoods. It thus consists of one curve $C_k(c)$ around each $p_k$. Denote its period by $\tau_k(c)$ and the Jacobian of the inverse coordinate change by $J_k$. By polar integration and the coarea formula,
\[
 \tau_k(M_0-r^2)=\frac12\int_0^{2\pi}J_k(r\cos t,r\sin t)\,\dd t .
\]
The right-hand side is real analytic in $r$ at zero. Thus, if $T_w(c_j)=T$, the identity theorem gives $\sum_k\tau_k(c)=T$ for all $c$ close to $M_0$. If all regular closed streamlines have the same period, this identity holds with $T$ equal to $m$ times that period.

Continue the curves $C_k(c)$ towards lower levels by the flow of $-\nabla w/|\nabla w|^2$ on their maximal common interval $(c_*,M_0)$. Pulling the period integral back to a fixed curve by this analytic flow shows that each $\tau_k$ is real analytic. Hence $\sum_k\tau_k(c)=T$ throughout the interval.

Suppose that $c_*>0$. All these curves lie in the compact set $\{w\ge c_*\}\subset\Omega$. If $|\nabla w|$ were bounded away from zero on them as $c\downarrow c_*$, the flow would extend past $c_*$. Thus for some $k$ there are $b_n\downarrow c_*$ and $x_n\in C_k(b_n)$ such that $x_n\to p$ and $\nabla w(p)=0$. Since $\tau_k(b_n)\le T$, our observation implies that the whole curve $C_k(b_n)$ shrinks to $p$. This is impossible, since $w(p)=c_*<w(p_k)$ and the curve winds once around $p_k$ throughout the continuation. Thus $c_*=0$.

For each $k$, the union of $\{p_k\}$ and the curves $C_k(c)$, $0<c<M_0$, is open by construction. It is also relatively closed in $\Omega$, since for every $0<a<M_0$ its intersection with $\{w\ge a\}$ is compact by continuity of the flow. By connectedness, this union is all of $\Omega$. Thus $m=1$, $p_1$ is the only critical point and $\{w=c\}=C_1(c)$ is a regular simple closed curve of period $T$ for every $0<c<M_0$.

By a translation, we may assume from now on that $w$ attains its maximum at the origin. Set
\[
 u=M_0-w,\quad G_h=\{x\in\Omega:u(x)<h\},\quad
 \Gamma_h=\partial G_h=\{u=h\},\quad 0<h<M_0 .
\]
Then $\Delta u=1$ in $\Omega$, $u(0)=0$, $u>0$ in $\Omega\setminus\{0\}$ and $u=M_0$ on $\partial\Omega$. By~\eqref{isoperiod} and the coarea formula,
\[
 \frac{\dd}{\dd h}|G_h|
 =\int_{\Gamma_h}\frac{\dS}{|\nabla u|}
 =T_w(M_0-h)=T .
\]
Since $G_h$ shrinks to the origin as $h\downarrow0$, we integrate the above identity and apply the divergence theorem in $G_h$ to get
\begin{equation}\label{flux}
 |G_h|=Th,\qquad
 \int_{\Gamma_h}|\nabla u|\,\dS
 =\int_{G_h}\Delta u\,\dd x=Th,\qquad 0<h<M_0 .
\end{equation}
In particular, letting $h\uparrow M_0$ yields $|\Omega|=TM_0$. The first identity in~\eqref{flux} follows from the constancy of the period, whereas the second one
also uses the constancy of the vorticity. It is the second identity that enables us to introduce a flux parameter with the same range on all the level curves.

We point out that the first identity in~\eqref{flux} already implies that the critical point of $u$ is nondegenerate. Indeed, $D^2u(0)$ is nonnegative definite
and has trace one. If one of its eigenvalues were zero, then, after a rotation, for any $\varepsilon>0$ we would have $u(x)\le x_1^2+\varepsilon x_2^2$ in a
neighborhood of the origin. For $h>0$ sufficiently small, the ellipse $\{x_1^2+\varepsilon x_2^2<h\}$ lies in this neighborhood and hence in $G_h$. It follows that $Th\ge\pi h/\sqrt{\varepsilon}$, which is impossible for $\varepsilon$ small.

\subsection{The equations for the parametrization}\label{parameq}

If we parametrize $\Gamma_h$ by the time along the flow, the speed is $|\nabla u|$. We shall instead use the flux identity in~\eqref{flux} to choose a parameter for which the equations remain meaningful even when the projection onto the physical plane degenerates.

We identify $(x_1,x_2)$ with $x_1+ix_2$ so that multiplication by $i$ amounts to a counterclockwise rotation through $\pi/2$. Write $[v,w]=v_1w_2-v_2w_1$ and $\dc
u=-u_{x_2}\dd x_1+u_{x_1}\dd x_2$. The latter is a real one-form. On $\Gamma_h$, oriented counterclockwise, $\dc u=|\nabla u|\,\dS$. Hence by~\eqref{flux},
\[
 \int_{\Gamma_h}\dc u=Th.
\]
To fix a starting point on each $\Gamma_h$, take an integral curve of $\nabla u/|\nabla u|^2$. Along this curve $u$ increases at unit rate. Since $\{h'\le u\le
h''\}$ is compactly contained in $\Omega\setminus\{0\}$ for $[h',h'']\subset(0,M_0)$, the curve meets each $\Gamma_h$ at exactly one point.
Starting at this point, parametrize $\Gamma_h$ in the positive direction by $\theta\in\T_T:=\R/(T\mathbb Z)$ such that $h\,\dd\theta=\dc u$ along $\Gamma_h$.
Denote the corresponding point in the plane by $Z(h,\theta)$. On the whole annulus, we have
\[
 Z^*(\dc u)=h\,\dd\theta+A\,\dd h,\qquad A(h,0)=0 .
\]
Here $A=\dc u(Z_h)$ and $A(h,0)=0$ by the choice of the starting points. We have
\[
 Z_\theta=\frac{h\,i\nabla u}{|\nabla u|^2},\qquad
 Z_h=\frac{\nabla u+A\,i\nabla u}{|\nabla u|^2}.
\]
In fact, the first identity follows from $\dd u(Z_\theta)=0$ and $\dc
u(Z_\theta)=h$, and the second one from $\dd u(Z_h)=1$ and $\dc u(Z_h)=A$. Thus
$Z_h=(A-i)Z_\theta/h$ and $[Z_h,Z_\theta]=|Z_\theta|^2/h$. On the other hand,
\[
  \dd(h\,\dd\theta+A\,\dd h)=(1-A_\theta)\dd h\wedge\dd\theta
  =Z^*(\dd x_1\wedge\dd x_2),
\]
where we have used $\dd\dc u=\Delta u\,\dd x_1\wedge\dd x_2$ in the last equality. Combining these identities, we find that on the fixed circle $\T_T$,
\begin{equation}\label{system}
hZ_h=(A-i)Z_\theta,\qquad
A_\theta=1-\frac{|Z_\theta|^2}{h},\qquad A(h,0)=0 .
\end{equation}
Although $\theta$ has period $T$, it is in general different from the time along the flow. Since $u-|x|^2/4$ is harmonic, the analyticity of solutions to analytic
ordinary differential equations implies that $Z$ and $A$ are real analytic for $0<h<M_0$.

We now continue the real analytic solution $(Z,A)$ of~\eqref{system}, with $A$ real valued and both $Z$ and $A$ periodic in $\theta$ with period $T$. By the identity theorem, any two such continuations agree on their common interval of definition.
Taking their union, we obtain a maximal interval $0<h<h_*$ with $h_*\ge M_0$. No regularity of $\partial\Omega$ is assumed here. Note that in~\eqref{system} we do
not divide by $Z_\theta$. Irrespective of the injectivity of $Z$, we have
\begin{equation}\label{basic}
 \int_{\T_T}|Z_\theta|^2\dd\theta=Th,\quad
 |A|\le T,\quad [Z_h,Z_\theta]=\frac{|Z_\theta|^2}{h},\quad
 \dd\mu:=\frac{|Z_\theta|^2}{h}\,\dd h\,\dd\theta .
\end{equation}
The first equality follows by integrating the equation for $A_\theta$ over $\T_T$. To get the bound for $A$, integrate $A_\theta\le1$ from $0$ to $\theta$ and from
$\theta$ to $T$, respectively, and use $A(h,0)=A(h,T)=0$.

We add a point $o$ at the lower end of the parameter cylinder and set $D_H=\{h<H\}$, with $h(o)=0$. Since $Z$ maps $\{0<h<M_0\}$ diffeomorphically onto
$\Omega\setminus\{0\}$, we may use the original physical coordinates near $o$ and set $Z(o)=0$. Thus $D_H$ is a topological disk and $\mu(D_H)=TH$. Here $\mu$ counts the area in the physical plane with multiplicity. In particular, $TH$ need not be the area of $Z(D_H)$.
In what follows, $D_H$ and $\{h=H\}$ always refer to subsets of the parameter space.

\subsection{A local coordinate at a critical point of the projection}\label{charts}

What can we use as a coordinate at a point where $Z_\theta=0$? We shall construct another complex-valued function $F$ which serves this purpose wherever $\dd Z=0$. We give the details since, with this choice of coordinates, we only need complex analysis in one variable and can dispense with the construction of isothermal coordinates.

Let
\begin{equation}\label{frame}
 N=\partial_h-\frac A h\partial_\theta,\qquad
 M=\frac1h\partial_\theta,\qquad
 \alpha=h\,\dd\theta+A\,\dd h .
\end{equation}
Then $(N,M)$ is dual to $(\dd h,\alpha)$ and $MZ=iNZ$. For a real-valued function $v$, set
$\dc v=-(Mv)\dd h+(Nv)\alpha$. In particular,
\[
 \dd v=(Nv)\dd h+(Mv)\alpha,\qquad
 \dd v\wedge\dc v=\big((Nv)^2+(Mv)^2\big)\dd h\wedge\alpha.
\]
In the metric for which $(\dd h,\alpha)$ is an orthonormal coframe, $\dc v$ is the rotation of $\dd v$ through $\pi/2$. Writing $X=\re Z$ and $Y=\im Z$, we have
\[
 \dc X=\dd Y,\quad \dc Y=-\dd X,\quad
 \dd\dc h=\dd\alpha=\dd\mu=\dd X\wedge\dd Y
                  =\dd\dc(|Z|^2/4).
\]
It follows that $\dc V$ is closed, where $V=h-|Z|^2/4$. Near $o$, $\dc V$ is just the differential of a harmonic conjugate of $V$ in the original coordinates. Hence, its integral over a small circle about $o$ is zero. By Stokes' formula the same holds on every parameter circle. Thus the integral of $\dc V$ between any two points is independent of the path. Take $W$ such that $\dd W=\dc V$ and $W(o)=0$. We have
\begin{equation}\label{pair}
F=V+iW,\quad h=|Z|^2/4+\re F,\quad
MZ=iNZ,\quad MF=iNF,\quad NF=1-\overline Z\,NZ/2 .
\end{equation}
To verify the last equality, it suffices to note that
\[
NW=-MV, \qquad (N-iM)|Z|^2=2\overline Z\,NZ.
\]

In particular, $NZ$ and $NF$ cannot vanish simultaneously for $h>0$. Let $S$ be either $Z$ or $F$ such that $NS\ne0$ at a given point. Since
$[NS,MS]=|NS|^2>0$, we may use $S$ as a local coordinate. The other component $G$ satisfies $\dd G=NG(\dd h+i\alpha)=(NG/NS)\dd S$, which is just the Cauchy--Riemann equation in the $S$ coordinate. The changes of coordinates are holomorphic with nonvanishing derivatives, and $\dc$ agrees with the usual one in the plane. Near $o$ we use $Z=x_1+ix_2$ as before. We can therefore apply the maximum principle for harmonic functions and integrate by parts in these coordinates.

Since $Z$ is the identity near $o$, it cannot be constant on any open set. In particular, $Z$ is an open map and, in a suitable local coordinate $\zeta$ about
each point $p$, we have
\begin{equation}\label{localpower}
 Z=Z(p)+\zeta^m,\qquad m\in\mathbb N .
\end{equation}
Indeed, in any complex coordinate $s$ centered at $p$, write $Z-Z(p)=s^m g(s)$ with $g(0)\ne0$. Taking a holomorphic $m$th root of $g$ in a small disk, we see that $\zeta=sg(s)^{1/m}$ has nonzero derivative at the origin. This gives the usual local form of a holomorphic map (see~\cite{Donaldson}). The points where $m>1$ are called branch points. They are isolated in the interior.

By~\eqref{basic} and the Cauchy--Schwarz inequality, the length of the curve
$Z(H,\cdot)$ is at most $T\sqrt H$. Since $Z(o)=0$, the convex hull of this curve
contains the origin. Otherwise the curve would lie strictly on one side of a line
through the origin, contradicting the maximum principle applied to the projection of $Z$ onto the normal to this line. The distance of any point on the curve to the origin is therefore bounded by the diameter of the curve. Also, since $\re F(o)=0$, we have $\re F\le0$ at some point on $\{h=H\}$. In view of~\eqref{pair}, we conclude that
\begin{equation}\label{growth}
 2\sqrt H\le\max_{\{h=H\}}|Z|\le T\sqrt H,\qquad 0<H<h_* .
\end{equation}

\subsection{An example of degeneracy at the limiting level}

Even if $Z$ is one-to-one in the interior and the limiting level curve is regular in the parameter space, the function in the physical plane may fail to have a $C^1$ extension. To see this, let
\[
 Z(w)=w+w^2/2,\qquad K(w)=|Z(w)|^2/4-\re w/4,\qquad |w|\le1 .
\]
If $Z(w_1)=Z(w_2)$ and $w_1\ne w_2$, then $w_1+w_2=-2$, which is impossible in the
open unit disk. Thus $Z$ is one-to-one there. Moreover, $\Delta_w K=|Z^\prime|^2$,
so that $\Delta(K\circ Z^{-1})=1$. Writing $w=re^{i\theta}$, we get
\[
 K(1,\theta)=5/16,\qquad g(\theta):=K_r(1,\theta)=(3+2\cos\theta)/4>0 .
\]
However, $Z'(-1)=0$. If $K\circ Z^{-1}$ admitted a $C^1$ extension to a neighborhood of $Z(-1)$, the chain rule would give $\dd K(-1)=0$, a contradiction.

Let us check that the period is not constant in this example. Set $m=|Z'|^2$. On
$r=1$ one has $m_r=m=4g-1$ and $K_{rr}=m-g$. By the maximum principle $K<5/16$ in
the open disk. For $s<5/16$ sufficiently close to $5/16$, write $K(r,\theta)=s$ as $r=r(s,\theta)$. Differentiating the area enclosed by the projected curve with
respect to $s$, we obtain the period $\mathcal
T(s)=\int_0^{2\pi}(rm/K_r)(r(s,\theta),\theta)\dd\theta$. Hence
\[
 \mathcal T'(5/16-)=\int_0^{2\pi}\left(\frac{3m}{g^2}-\frac{m^2}{g^3}\right)\dd\theta
 =\frac{192\pi}{25\sqrt5}>0 .
\]
The last equality follows by differentiating
$\int_0^{2\pi}(a+2\cos\theta)^{-1}\dd\theta=2\pi/\sqrt{a^2-4}$ with respect to $a$
for $a>2$.

\section{Continuation at a finite height}\label{smooth}

Suppose, by way of contradiction, that $h_*<\infty$. We first use~\eqref{system} to prove smoothness up to $h=h_*$ and then apply a local continuation lemma. In neither step do we require a positive lower bound for $|Z_\theta|$.

\subsection{Strong convergence of the tangential derivative}

By~\eqref{basic}, $Z_\theta$ is bounded in $L^2$. In order to rule out a possible
loss of energy in the weak limit, we shall compute a signed area. The point is that the tangential transport term for the difference of the two curves drops out when we differentiate this area.

\begin{lemma}\label{compact}
As $h\uparrow h_*$, $Z(h,\cdot)$ converges strongly in $H^1(\T_T)$.
\end{lemma}
\begin{proof}
Set $t=\log h$ and $b_*=\log h_*$. In this proof we regard $Z$ and $A$ as functions
of $t$ and $\theta$. Since
\[
 Z_t=(A-i)Z_\theta,\qquad A_\theta=1-e^{-t}|Z_\theta|^2,\qquad
 \|Z_\theta(t)\|_2^2=Te^t
\]
and $|A|\le T$, $Z_t$ is uniformly bounded in $L^2(\T_T)$. Hence there exists $f\in
H^1(\T_T)$ such that $Z(t)\to f$ strongly in $L^2$ and $Z_\theta(t)\rightharpoonup
f'$ weakly in $L^2$ as $t\uparrow b_*$. Set
\[
 D(t)=Z(t)-f,\qquad
 E=\lim_{t\uparrow b_*}\|D_\theta(t)\|_2^2=Te^{b_*}-\|f'\|_2^2\ge0 .
\]
We have
\begin{equation}\label{defect}
 D_t=(A-i)D_\theta+g,\qquad g=(A-i)f'.
\end{equation}
Since $|A|\le T$ and $\int_{\T_T}|A_\theta|\le 2T$, the family $\{A(t)\}$ is
relatively compact in $L^1$. Indeed, divide $\T_T$ into $k$ intervals of equal
length and replace $A$ by its average on each interval. The error in $L^1$ is at
most $2T^2/k$, and for fixed $k$ the piecewise constant functions so obtained form a bounded set in a finite dimensional space. Passing to a subsequence converging almost everywhere and using the dominated convergence theorem with the weight $|f'|^2$, we see that $\{g(t)\}$ is relatively compact in $L^2$.

Denote the signed area of the closed curve $D$ by
$\mathcal S(D)=\frac12\int_{\T_T}[D,D_\theta]\,\dd\theta$.
Integrating by parts in $\theta$ and using~\eqref{defect}, we get
\[
 \frac{\dd}{\dd t}\mathcal S(D(t))
 =\int_{\T_T}[D_t,D_\theta]\,\dd\theta
 =\|D_\theta(t)\|_2^2+\int_{\T_T}[g(t),D_\theta(t)]\,\dd\theta
 \longrightarrow E .
\]
Here the last integral tends to zero by the weak convergence of $D_\theta(t)$ to
zero and the relative compactness of $\{g(t)\}$. Since $\mathcal S(D(t))\to0$, we
have
\begin{equation}\label{areaE}
 \lim_{t\uparrow b_*}\frac{\mathcal S(D(t))}{b_*-t}=-E .
\end{equation}

We now estimate the same area by integrating along characteristics. For $t\le s<b_*$, let
\[
 \partial_s\Phi_{s,t}=-A(s,\Phi_{s,t}),\qquad
 \Phi_{t,t}(\theta)=\theta,\qquad P_{s,t}v=v\circ\Phi_{s,t}.
\]
Differentiating with respect to the initial value $\theta$ gives
$\partial_\theta\Phi_{s,t}=\exp(-\int_t^s A_\theta(\tau,\Phi_{\tau,t})\dd\tau)$.
Since $A_\theta\le1$, a change of variables yields
\[
 \partial_\theta\Phi_{s,t}\ge e^{-(s-t)},\qquad
 \|P_{s,t}\|_{L^2\to L^2}\le e^{(s-t)/2},\qquad
 |\Phi_{s,t}(\theta)-\theta|\le T(s-t) .
\]
In the last inequality we have taken a lift to $\R$. Approximating by smooth
functions, we obtain $P_{s,t}v-v\to0$ in $L^2$ as $t\uparrow b_*$, uniformly for
$t\le s<b_*$ and for $v$ in any fixed compact subset of $L^2$.

Integrating~\eqref{defect} along $\Phi_{s,t}$ and using $\|P_{s,t}D(s)\|_2\to0$ as
$s\uparrow b_*$, we have
\begin{equation}\label{transport}
 D(t)=i\int_t^{b_*}P_{s,t}D_\theta(s)\,\dd s
       -\int_t^{b_*}P_{s,t}g(s)\,\dd s .
\end{equation}
To justify the integration, one may first work on a compact time interval and
approximate $f$ in $H^1$ by smooth functions. The $L^2$ norm of the first integral in~\eqref{transport} is bounded by $(b_*-t)(\sqrt E+o(1))$. The second integral divided by $b_*-t$ differs from the average of $g$ over $(t,b_*)$ by $o_{L^2}(1)$.
These averages form a relatively compact set in $L^2$. Indeed, take a finite
$\epsilon$-net for the range of $g$. Each average is within $\epsilon$ of the convex hull of this finite set, which is compact.

Substituting~\eqref{transport} into $\mathcal S(D(t))$, we see that the contribution of the second integral is $o(b_*-t)$ since $D_\theta(t)\rightharpoonup0$ in $L^2$.
Thus
\[
 \limsup_{t\uparrow b_*}\frac{|\mathcal S(D(t))|}{b_*-t}
 \le \frac12\sqrt E\sqrt E=\frac E2 .
\]
Comparing this with~\eqref{areaE} gives $E=0$. Note that the factor $1/2$ in the
definition of the signed area is retained in the last estimate, whereas it cancels out upon differentiation since the two resulting integrals are equal.
\end{proof}

\subsection{Estimates for higher order tangential derivatives}

We shall make repeated use of the fact that the period is independent of the height. Roughly speaking, differentiation in the normal direction amounts, up to terms of lower order, to tangential differentiation followed by multiplication by $-i$. Thus, after an even number of differentiations of the period identity, integration by parts along the circle gives a positive square as the leading term.

We return to the variable $h$. Let $b=NZ$, $m=|b|^2$ and write $\dd y=h\,\dd\theta$
on each circle, so that $M=\partial_y$. By~\eqref{system} and~\eqref{frame},
\begin{equation}\label{comm}
 [N,M]=-mM,\qquad Nb=-iMb-mb,\qquad
 \frac{\dd}{\dd h}\int f\,\dd y=\int (Nf+mf)\,\dd y .
\end{equation}
Here $[N,M]$ denotes the commutator of the two vector fields. To check the second
identity, apply $N$ to $MZ=ib$ to get $iNb=Mb-im b$. The last identity follows from
\[
 \frac{\dd}{\dd h}\int_{\T_T}f h\,\dd\theta
 =\int_{\T_T}(hNf+A f_\theta+f)\dd\theta
 =\int_{\T_T}(hNf+hmf)\dd\theta .
\]
Note that $\int m\,\dd y=T$, which is the period identity in the new coordinates.
Hence for any $n\ge1$,
\begin{equation}\label{inversion}
 0=\int (N+m)^{2n}m\,\dd y
    =2^{2n}\int|M^n b|^2\,\dd y+\mathcal R_n .
\end{equation}
Here $\mathcal R_n$ is a finite linear combination of integrals of products of
$2p+2$ factors, each of which is $b$, $\bar b$ or a tangential derivative of one of them. The total order of differentiation in each product is $2n-p$ for some $p\ge1$.

To see this, commute $N$ with the $M$'s and use~\eqref{comm} to eliminate $Nb$ and $N\bar b$. More precisely,
\[
 N(M^j b)= -iM^{j+1}b-M^j(mb)
      -\sum_{\nu=0}^{j-1}M^\nu\big(mM^{j-\nu}b\big).
\]
The corresponding formula for $\bar b$ is obtained by replacing $-i$ by $i$. Thus
each application of $N+m$ either increases the total order of differentiation by one or introduces two more factors without changing this order. Keeping only the terms obtained by the first operation at every step, we get
\[
 \sum_{j=0}^{2n}\binom{2n}{j}(-i)^j i^{2n-j}
 \int M^j b\, M^{2n-j}\bar b\,\dd y
 =2^{2n}\int|M^n b|^2\,\dd y ,
\]
where we have integrated by parts in each term so that both factors are
differentiated $n$ times. This proves~\eqref{inversion}.

We first consider the case $n=1$. Let $J=\im(Mb\,\bar b)$. By~\eqref{comm},
$Nm=2J-2m^2$ and $NJ=-\re(M^2b\,\bar b)+|Mb|^2-3mJ$. It follows that
\[
 0=\int(4|Mb|^2-8mJ+3m^3)\,\dd y,\qquad
 \int |Mb-imb|^2\,\dd y=\tfrac14\int m^3\,\dd y .
\]
Let $L=\max|b|$ on the circle under consideration. The last equality implies that
$\|Mb\|_2\le2\sqrt T L^2$. If $L$ tended to infinity along a sequence of heights
approaching $h_*$, the Cauchy--Schwarz inequality would give $|b|\ge L/2$ on an
interval of length $1/(16TL^2)$ starting from a maximum point of $|b|$. On this
interval we would have $\int m\,\dd y\ge1/(64T)$. This contradicts Lemma~\ref{compact}. In fact, $m\,\dd y=|Z_\theta|^2\dd\theta/h$ and the strong
convergence of $Z_\theta$ in $L^2$ implies the convergence of $|Z_\theta|^2$ in
$L^1$. Hence the integrals over intervals of length tending to zero tend to zero
uniformly. We have thus obtained a uniform bound for $L$ and consequently a uniform $H^1$ bound for $b$.

Let $n\ge2$ and suppose that $b$ is uniformly bounded in $H^{n-1}$. If a factor in $\mathcal R_n$ is differentiated more than $n$ times, integrate by parts until its order is $n$. The total order of all the other factors is then at most $n-1$. By the one-dimensional Sobolev embedding, all factors of order at most $n-2$ are bounded in $L^\infty$. If there is a factor of order $n$, there is at most one of order $n-1$, and we use the Cauchy--Schwarz inequality. If there is no factor of order $n$, there are at most two of order $n-1$, except when $n=2$ and there are three factors of order one. In the latter case we use
$\|Mb\|_2^2\|Mb\|_\infty\le C(1+\|M^2b\|_2)$.
It follows from~\eqref{inversion} that
\[
 \|M^n b\|_2^2\le C_n(1+\|M^n b\|_2).
\]
Since the period $Th$ of the $y$ variable is bounded from above and away from zero as $h\uparrow h_*$, this completes the induction.

By the one-dimensional Sobolev embedding, all the tangential derivatives of $b$ are uniformly bounded. The same is true of $A$ since $A_\theta=1-hm$ and $A(h,0)=0$.
Using $b_h=(A-i)Mb-mb$ and~\eqref{pair} successively, we obtain uniform bounds for all the mixed derivatives of $b,A,Z$ and $F$. Thus these functions are smooth up to $h=h_*$, where $NZ$ and $NF$ still cannot vanish simultaneously.

\subsection{Continuation across the limiting circle}\label{endfinite}

To continue the solution beyond $h_*$, we need the following lemma. Its proof uses the period identity throughout an annulus on the inner side of the limiting circle. Bounds for derivatives of all orders alone would not suffice for analytic
continuation.

\begin{lemma}[Continuation across a circle]\label{collar}
Suppose that $(Z,F)$ given by~\eqref{system} and~\eqref{pair} is smooth up to
$\{h=h_*\}$ and that~\eqref{basic} holds on the inner side. Then $(Z,F)$ admits an
extension to an annulus containing the limiting circle in its interior. Both
components are holomorphic in local conformal coordinates, their differentials do
not vanish simultaneously, and the differential of $|Z|^2/4+\re F$ is nowhere zero.
The extension agrees with the given map on the inner side.
\end{lemma}

\begin{proof}[Proof that $h_*=\infty$ assuming Lemma~\ref{collar}]
Let us explain how to continue the solution of~\eqref{system}. On the new annulus we
still write $h=|Z|^2/4+\re F$. Since $\dd h\ne0$, the nearby level curves are
regular circles. The flux $\int_{\{h=s\}}\dc h$ is real analytic in $s$. Indeed,
using the metric $|\dd Z|^2+|\dd F|^2$, we can pull the integral back to a fixed
circle by the flow of the analytic vector field $\nabla h/|\nabla h|^2$. The flux is
$Ts$ on the inner side and hence also on the outer side.

Continue the starting points $\theta=0$ along the same vector field, which is
uniquely determined by $\dd h(N)=1$ and $\dc h(N)=0$. Integrating $\dc h/s$ along
each circle, we recover an analytic parameter $\theta$ agreeing with the original
one. Repeating the computation in Section~\ref{parameq} with $\dd\dc h=\dd X\wedge\dd
Y$ yields~\eqref{system} without using the invertibility of $Z$. This contradicts
the maximality of $h_*$. Therefore
\begin{equation}\label{infty}
 h_*=\infty .\qedhere
\end{equation}

\end{proof}

\noindent The proof of Lemma~\ref{collar} occupies the next four sections. The
reader may proceed directly to \skiptoglobal, where we shall only use~\eqref{infty}
and the properties of the parametrization already established.

\section{A variational problem on an annulus}\label{variation}

In this section and the next three sections we prove Lemma~\ref{collar}. Subtract
$h_*$ from the second component $F$ and denote the translated height again by $h$. Thus, the limiting circle is $\Gamma=\{h=0\}$ and the map is given on the side $h<0$. We have to extend both components across $\Gamma$ in such a way that they satisfy the Cauchy--Riemann equations and agree with the given functions on $h<0$. We first extend them smoothly. By fixing a linear combination of the two components as a local coordinate, we shall reduce the problem to finding one complex-valued correction.

\subsection{Choice of a local coordinate}

On $\Gamma$, let $y=h_*\theta$ and extend $y$ to be constant along the integral
curves of $N$. We use the translated height $h$ and $y$ as coordinates on the inner annulus. Denote by $X_0=(Z_0,F_0)$ a smooth extension of the translated map from $h\le0$ to both sides of $\Gamma$. One may use Seeley's extension
theorem~\cite{Seeley} or proceed as follows. Let $a_j(y)$ be the trace at $h=0$ of the $j$th derivative of the given map with respect to $h$. Take a smooth cut-off function $\chi_*$ with compact support, equal to $1$ near the origin. For $h>0$, set
\[
 X_0(h,y)=\sum_{j=0}^\infty \chi_*(\lambda_j h)\frac{h^j}{j!}a_j(y).
\]
For $j\ge1$, choose $\lambda_j$ so large that the $C^{j-1}$ norm of the $j$th term is at most $2^{-j}$. This is possible since differentiation up to order $j-1$ leaves at least one factor $\lambda_j^{-1}$ on the support of the term. The series converges in every fixed $C^k$ norm and all its derivatives at $h=0$ agree with the prescribed ones. Of course, the resulting extension need not satisfy the Cauchy--Riemann equations.

We now redefine the first coordinate on the outer side by setting
\[
 h=|Z_0|^2/4+\re F_0 .
\]
The new $h$ coincides with the old one on the inner side. In particular, its
derivative with respect to the old $h$ is one on $\Gamma$. Thus $(h,y)$ still gives real coordinates, with $h<0$ on the inner side. We claim that there exists
$\lambda\in\C$ such that
\[
 s=Z_0+\lambda F_0
\]
is an orientation-preserving local coordinate at every point of a sufficiently thin annulus. Indeed, $(Z_0)_y$ and $(F_0)_y$ do not vanish simultaneously on $\Gamma$.
At points where $(F_0)_y=0$, any $\lambda$ will do. At the remaining points we only need to avoid the values of $-(Z_0)_y/(F_0)_y$. The open set where the denominator does not vanish is a countable union of compact arcs. On each arc the range of the quotient is a smooth curve of area zero. We can therefore choose a single $\lambda$ such that $s_y\ne0$ everywhere on $\Gamma$. By~\eqref{frame}, \eqref{pair} and our choice of $y$, $s_h=-i s_y$ on $\Gamma$, so the Jacobian is $|s_y|^2$. The claim follows by shrinking the annulus.

On the inner side, both $Z_0$ and $F_0$ are holomorphic functions of $s$ locally. We
emphasize that $s$ need only be locally one-to-one. Two different portions of the
annulus are treated separately even if their images in the $s$-plane overlap.

Write $s=\sigma+i\tau$ and set, in each coordinate chart,
\[
 \dV=\dd\sigma\,\dd\tau,\qquad
 \der=\tfrac12(\partial_\sigma-i\partial_\tau),\qquad
 \pbar=\tfrac12(\partial_\sigma+i\partial_\tau).
\]
These definitions agree on the overlaps of the charts. We denote by $p[z]$ the
endpoint of the lift of the line segment $s(p)+[0,1]z$ starting at $p$. On a
slightly smaller closed annulus, $p[z]$ is well defined for $|z|$ uniformly small,
as is seen by taking a finite cover by coordinate charts and using uniqueness of the
lift. In each chart the translation preserves $\dV$.

Since $\pbar F_0$ vanishes on the inner side and the extension is smooth, all the
normal derivatives of $\pbar F_0$ vanish on $\Gamma$. Taylor's formula yields
\begin{equation}\label{flat}
 R_0=\pbar F_0=0\quad(h\le0),\qquad |R_0|\le C_j h^j\quad(h>0,\ j=1,2,\dots).
\end{equation}

\subsection{The minimizer and its Euler--Lagrange equation}

We work on a smaller annulus, keeping the above extension and the bounds for its
derivatives fixed. Let $h_0=-\ell$ and $\A=\{h_0<h<\ell\}$, where $\ell>0$ is
sufficiently small. In the proof of Lemma~\ref{collar}, $w$ will denote a
complex-valued correction, unrelated to the torsion function in Section~\ref{intro}.
For $w\in H^5_0(\A;\C)$, set
\begin{equation}\label{variation-X}
 F=F_0+w,\quad Z=s-\lambda F,\quad H=|Z|^2/4+\re F,\quad R=\pbar F .
\end{equation}
Since $\dd\bar s\wedge\dd s=2i\,\dV$, we have
\begin{equation}\label{residual}
 \pbar Z=-\lambda R,\qquad \dd F\wedge\dd Z=\dd F\wedge\dd s=2iR\,\dV .
\end{equation}
Thus both Cauchy--Riemann equations are satisfied once $R=0$. The second identity
in~\eqref{residual} will enable us to estimate $R$ by means of Stokes' formula.

Write $\|w\|_5^2=\sum_{|\alpha|\le5}\|D^\alpha w\|_2^2$, where $D$ denotes real
differentiation in the $s$ coordinate. Here $H^5_0$ is the closure of the space of
compactly supported smooth functions in this norm. Since the change of coordinates
is smooth and nonsingular, this norm is equivalent to the usual Sobolev norm. For
$w$ in the closed ball $\mathcal B=\{\|w\|_5\le\eps_0\}$ of $H^5_0(\A;\C)$, we have
\begin{equation}\label{small}
 \|w\|_{C^3}\le C\eps_0,\qquad
 \|w\|_\infty\le C\ell^2\eps_0,\qquad
 \|Dw\|_\infty\le C\ell\eps_0 .
\end{equation}
To get the first inequality, extend $w$ by zero to the fixed annulus and apply the two-dimensional Sobolev embedding theorem~\cite{Taylor}. The other two follow by integrating twice and once, respectively, in $h$, since $w$ and $Dw$ have zero trace on $h=h_0$. In particular, the constants are independent of $\ell$. We use the $H^5$ norm both to control the derivatives up to order three in $L^\infty$ and to retain a positive square in the first derivative estimate for a minimizer. Since $H-h=2\re((1/2-\lambda\bar Z_0/4)w)+|\lambda w|^2/4$, taking $\eps_0$ sufficiently small gives
\begin{equation}\label{height}
 |H-h|\le C\ell^2\eps_0,\qquad |D(H-h)|\le C\ell\eps_0,\qquad
 H_h\ge1/2,\quad H|_{\partial\A}=h .
\end{equation}
In particular, for each fixed $y$, $H(h,y)$ is strictly increasing in $h$.

For $t>1$ and $0<a\le\ell/100$, let
\[
 d_0=H-h_0,\quad d=a-H,\quad d_+=\max(d,0),\quad
 W=e^{td_+^2/2},\quad
 \A_a=\{p\in\overline\A:H(p)\le a\}.
\]
It is important to distinguish the fixed coordinate $h$ from the height $H$, which depends on $w$. The inner boundary $H=h_0$ is fixed, while the curve $H=a$ varies with $w$. The weight $W$ is equal to one for $H\ge a$ and grows exponentially in $t$ for fixed $H<a$. In order to continue the map across $h=0$, we shall have to keep $a$ bounded away from zero as $t\to\infty$. Consider the minimization problem
\begin{equation}\label{energy}
 e(t,a)=\min_{w\in\mathcal B} E_{t,a}(w),\qquad
 E_{t,a}(w)=\|w\|_5^2+\int_\A W|R|^2\,\dV .
\end{equation}
For fixed $t$ and $a$, the existence of a minimizer follows from weak compactness, the compact embedding of $H^5$ into $C^2$ and the weak lower semicontinuity of the norm. As long as
\begin{equation}\label{threshold}
 e(t,a)<\eps_0^2/2 ,
\end{equation}
every minimizer lies in the interior of $\mathcal B$. Let $B=1/2-\lambda\bar Z/4$.
The real variation of $H$ in the direction $\psi$ is $\delta H=2\re(B\psi)$. Since $x\mapsto(x_+)^2$ is differentiable at zero, we have $\delta W=-td_+W\,\delta H$ without a boundary term from the variation of $\A_a$. The first variations of $E_{t,a}$ in the directions $\psi$ and $-i\psi$, divided by two, give the real and imaginary parts of the same equation. We thus obtain
\begin{equation}\label{EL}
 \langle w,\psi\rangle_5+\int_\A W\bar R\,\pbar\psi\,\dV
   =t\int_\A d_+ W|R|^2 B\psi\,\dV ,
 \qquad \psi\in H^5_0(\A;\C).
\end{equation}
Our inner product is linear in the second argument. Whenever we consider a minimizer below, we assume that~\eqref{threshold} holds. All estimates are uniform in the choice of the minimizer and in $0<a\le\ell/100$.

\subsection{An estimate for the weighted integral in the interior}

Our aim is to choose $a=a(t)$ with a positive limit as $t\to\infty$ so
that~\eqref{threshold} continues to hold. Indeed, wherever $a(t)-H\ge c>0$, we then have $W\ge e^{tc^2/2}$, and hence the $L^2$ norm of $\pbar F$ on this set tends to zero exponentially fast. Set
\begin{equation}\label{rdef}
 \begin{gathered}
 r=\sqrt{(\log t)/t},\qquad \rho=Lr,\qquad
 v=\sqrt W\,\bar R,\qquad b=d_0^8d^6,\\
 A_t=\int_{\A_a} b|v|^2\,\dV,\qquad
 J_t=\int_{\{r/2\le d\le2\rho\}} |v|^2\,\dV .
 \end{gathered}
\end{equation}
On $\A_a$, $d_0$ and $d$ are the differences in height from the inner and the outer boundary, respectively. The large constant $L$ will be fixed in
Section~\ref{central}. The choice of $r$ is due to the equality $e^{-ctr^2}=t^{-c}$.
By taking a sufficiently large multiple of $r$, one can make the Gaussian tail away from the diagonal decay like any prescribed negative power of $t$. The next two sections are devoted to the proof of the following estimate.

\begin{proposition}\label{Abound}
There exist constants $L>1$ and $t_1,C>0$ such that if $t\ge t_1$, $0<a\le\ell/100$
and~\eqref{threshold} holds, then every minimizer satisfies
\begin{equation}\label{key}
 A_t\le C t^{-3}+C\rho^6 J_t .
\end{equation}
\end{proposition}

Let us explain the choice of the powers in~\eqref{key}. In differentiating the
weight with respect to $t$, we need to estimate the integral of $d^2|v|^2$ over the region where $d\ge\rho$. Away from the inner boundary, we lose a factor $\rho^{-4}$ in passing from the estimate for $d^6|v|^2$ to that for $d^2|v|^2$. Now $t^{-3}\rho^{-4}=L^{-4}/(t\log^2t)$ is integrable at infinity. The other term, however, becomes $\rho^{-4}\rho^6 J_t=\rho^2J_t$, for which the bound $J_t\le C$ does not give integrability. In Section~\ref{cross} we shall choose $a(t)$ decreasing so that the derivative of $\log W$ with respect to $t$ is negative in this thin layer. This will take care of the contribution of $J_t$ to the growth of the minimum energy. The estimates in~\eqref{flat} suffice for this choice.

\section{The period identity and an upper bound for a double integral}\label{uppersec}

We introduce a real double integral $Q_t$ whose kernel depends on the unknown
functions $Z$ and $F$. We would like the kernel to have two properties. Near the
diagonal it should behave like a Gaussian, so that we can recover a positive
integral from $Q_t$ in the next section. At the same time, we should be able to
integrate by parts in each variable to reduce the two area integrals to integrals
along curves. It is in this second computation that we shall use the constancy of
the period on the inner side. All the computations will be made on the fixed
annulus.

\subsection{Polarization and Gaussian decay}

For $w\in\mathcal B$, write $H=Z\bar Z/4+(F+\bar F)/2$. We polarize this expression
by evaluating $Z,F$ at $p$ and their complex conjugates at $q$. More precisely, let
\[
 P(p,q)=\tfrac14 Z(p)\overline{Z(q)}+\tfrac12(F(p)+\overline{F(q)}),\quad
 \Psi(p,q)=\tfrac12(a-P(p,q))^2,\quad \varphi(p)=\Psi(p,p).
\]
Then $P(p,p)=H(p)$, $P(q,p)=\overline{P(p,q)}$ and $W=e^{t\varphi}$ on $\A_a$. Set
$D(p,q)=\varphi(p)+\varphi(q)-2\re\Psi(p,q)$. Denoting $\xi=P(q,p)-H(p)$ and
$\tau=|Z(q)-Z(p)|^2/4$, we have, by a direct computation,
\begin{equation}\label{Dformula}
 H(q)-H(p)=2\re\xi+\tau,\qquad
 D=|\xi|^2-d(p)\tau+2\tau\re\xi+\tau^2/2 .
\end{equation}
A subscript $0$ will indicate that $w=0$. For $p\in\Gamma$, the differential of
$q\mapsto P_0(q,p)$ at $q=p$ is $h_s(p)\dd s$, which is invertible. By compactness
and~\eqref{small}, on a sufficiently thin annulus the real differential of $q\mapsto
P(q,p)$ at $q=p$ maps every unit vector to a vector of length at least $2c$ for some
$c>0$. Taylor's formula and the uniform bound on the second derivatives then give
$|\xi|\ge c|p-q|$ and $\tau\le C|p-q|^2$ for $p$ and $q$ sufficiently close. Here
$|p-q|$ denotes the distance in the $(h,y)$ coordinates, which is locally equivalent
to the distance in the $s$ coordinate.

Let $\chi=\chi(y_p-y_q)$ be a smooth real-valued even function which is one when the circular distance is less than $\delta/2$ and zero when it is greater than $\delta$. Take $\delta$ sufficiently small and then $\ell\ll\delta$ so that any pair of points in $\supp\chi$ lie in a common coordinate chart. It follows from~\eqref{Dformula} that on $\A_a^2\cap\supp\chi$,
\begin{equation}\label{decay}
 c|p-q|^2\le D(p,q)\le C|p-q|^2,\qquad
 \frac{|e^{t\Psi(p,q)}|}{\sqrt{W(p)W(q)}}=e^{-tD(p,q)/2}.
\end{equation}
On $\supp\dd\chi$, we have $D\ge c\delta^2$ and $\varphi\le C\ell^2$, whence
$|e^{t\Psi}|\le e^{-ct}$. The above polarization and Gaussian estimate are closely related to the construction of local Bergman kernels by Berman, Berndtsson and Sj\"ostrand~\cite[Section~2]{BBS}. See also Hitrik and Stone~\cite{HS} for smooth weights. Here $Z$ and $F$ need not be holomorphic at this stage. The estimate~\eqref{decay} follows directly from~\eqref{Dformula} and the closeness of their first derivatives to those of the given map.

\subsection{Two integrations by parts}\label{stokespart}

For $z\in\C$, set
\begin{equation}\label{Q}
 \begin{aligned}
 k(z)&=(z-h_0)^8(a-z)^4 e^{t(a-z)^2/2},\\
 Q_t&=\frac1t\iint_{\A_a^2}\chi\,k''(P(p,q))R(p)\overline{R(q)}\,\dV_p\,\dV_q .
 \end{aligned}
\end{equation}
By symmetry, $Q_t$ is real. We use $k''$ in the definition of $Q_t$ so that after
applying Stokes' formula once in each variable we are left with $k$ on the boundary.
The orders of the zeros of $k$ at the two endpoints are chosen so that the leading term of $k''$ on the diagonal contains precisely the factor $b$ in~\eqref{rdef}.

\begin{lemma}\label{upper}
Let $C_{\mathrm{en}}>0$. If $w\in\mathcal B$ and $\int_\A W|R|^2\,\dV\le C_{\mathrm{en}}$,
then $|Q_t|\le Ct^{-3}$, where $C$ is independent of $t,a$ and $w$.
\end{lemma}

\begin{proof}
Let $C_0=\{H=h_0\}$ and $C_1=\{H=a\}$, both oriented in the direction of increasing $y$. Denote by $\mathcal I_{ij}$ the iterated integral of
$\chi k(P)\dd Z(p)\dd\overline{Z(q)}$ over $C_i\times C_j$. Write $\Delta=C_1-C_0$ and extend the notation for the subscripts by linearity. Since
\[
 \dd_pP\wedge\dd Z(p)=iR(p)\dV_p,\qquad
 \dd_qP\wedge\dd\overline{Z(q)}=-i\overline{R(q)}\dV_q ,
\]
applying Stokes' formula successively in $p$ and $q$ yields
\begin{equation}\label{stokes}
 tQ_t=\mathcal I_{\Delta\Delta}+O(e^{-ct})
 =\mathcal I_{00}-\mathcal I_{11}
   +\mathcal I_{\Delta1}+\mathcal I_{1\Delta}+O(e^{-ct}).
\end{equation}
To check the signs and the constants, fix $q$ first. By~\eqref{residual},
\[
 \dd_p\big(k'(P)\dd Z(p)\big)=i k''(P)R(p)\dV_p .
\]
Using next $\dd_q(k(P)\dd\overline{Z(q)})=-i k'(P)\overline{R(q)}\dV_q$, we see that
the product of the two constants is one. All the terms containing $\dd\chi$ are
exponentially small by~\eqref{decay}. The second equality in~\eqref{stokes} follows
by expanding $(C_1-C_0)\times(C_1-C_0)$ and keeping a difference of curves in one
variable in each of the last two integrals.

For $q\in C_1$, we have $W(q)=1$ and $|a-P|\le C|p-q|$. Thus on $\supp\chi$,
\[
 \frac{|k(P)|}{\sqrt{W(p)}}\le Ct^{-2}e^{-ct|p-q|^2},
 \qquad
 \frac{|k'(P)|}{\sqrt{W(p)}}\le Ct^{-3/2}e^{-ct|p-q|^2}.
\]
In particular, $|\mathcal I_{11}|\le Ct^{-2}$. To estimate $\mathcal I_{\Delta1}$,
apply Stokes' formula in the first variable and integrate first in $q\in C_1$.
By~\eqref{height}, $C_1$ is a graph with uniformly bounded slope, so the integral of
the Gaussian over $C_1$ is at most $Ct^{-1/2}$. Using $\|\sqrt W R\|_1\le C$ and
symmetry, we get
$|\mathcal I_{\Delta1}|+|\mathcal I_{1\Delta}|\le Ct^{-2}$.

It remains to prove $|\mathcal I_{00}|\le Ct^{-2}$. Since $w=0$ on $C_0$, this
integral involves only the given map on the inner side. Lemma~\ref{fibrelemma} below
gives the slightly better bound $Ct^{-5/2}$, which together with~\eqref{stokes}
proves the lemma.
\end{proof}

\subsection{The inner boundary integral and the constancy of the period}

\begin{lemma}\label{fibrelemma}
For $\ell>0$ sufficiently small and fixed, $|\mathcal I_{00}|\le Ct^{-5/2}$, where
$C$ is independent of $a$ and $t$.
\end{lemma}
\begin{proof}
\step{Step 1. A complex parameter for pairs of points of equal height} For $p$ and
$q$ on the inner side, let $\Theta=\dd Z_0(p)\wedge\dd\overline{Z_0(q)}$. Then
\[
 \dd\Theta=0,\qquad \dd P_0\wedge\Theta=0 .
\]
The second equality follows from $R_0=0$. Indeed, $\dd F_0(p)$ and $\dd Z_0(p)$ are
multiples of the differential of the same complex coordinate, and the conjugate
statement holds in the $q$ variable. We shall restrict these identities to the
three-dimensional set of pairs of points of equal height. The purpose of introducing
a complex parameter is to extend the period identity for real heights to a family of
closed curves in this set. The idea of factoring out the differential of the
parameter from a two-form and integrating the remaining one-form over a closed curve
goes back to the Gelfand--Leray construction (see~\cite[Chapter~5]{Zoladek}). We
give the computation in coordinates.

Let $p=(h,y)$, $q=(h,y+\theta)$ and write $P_0(p,q)=x+i\beta$. At $\theta=0$ we have
\[
 \left.\partial_\theta P_0(p,q)\right|_{\theta=0}
 =\tfrac14 Z_0\overline{(Z_0)_y}+\tfrac12\overline{(F_0)_y}
 =\tfrac12(\dd h-i\dc h)(\partial_y).
\]
Thus $\partial_\theta\beta=-\dc h(\partial_y)/2\le-c<0$ at $\theta=0$. Indeed, $\dc
h(\partial_y)=1$ on $\Gamma$ and remains bounded below by a positive constant in a
smaller one-sided neighborhood. By the implicit function theorem we can solve for
$\theta=\theta(h,y,\beta)$. Since
\[
 0\le h-x=\tfrac18|Z_0(p)-Z_0(q)|^2\le C\beta^2,\qquad
 (\partial_h x)_{y,\beta}=1+O(\beta^2),
\]
we can also solve for the common height $h$. To obtain the second estimate we have
used $\theta,\partial_h\theta=O(|\beta|)$. More precisely, first fix the above
coordinates for $-\delta_1<h\le0$. Choose $C_*>C$ and then $\beta_0>0$ sufficiently
small. For any
\[
 z=x+i\beta\in\mathcal P
 =\{-\delta_1/2<x<-C_*\beta^2,\ |\beta|<2\beta_0\}
\]
and any $y$, the resulting height $h$ belongs to $(-\delta_1,0)$. We thus have real
coordinates $(x,\beta,y)$ on this part of the set of pairs of equal height, with
$P_0=z=x+i\beta$.

\step{Step 2. Use of the period identity} Restrict $\Theta$ to the above three
variables. Since $\dd z\wedge\Theta=0$, we may write
\[
 \Theta=C(x,\beta,y)\,\dd z\wedge\dd y+
         D_1(x,\beta,y)\,\dd x\wedge\dd\beta .
\]
Indeed, if the coefficients of $\dd x\wedge\dd y$ and $\dd\beta\wedge\dd y$ are $C$
and $C_2$, respectively, the identity $\dd z\wedge\Theta=0$ amounts to $C_2=iC$.
Since $\dd\Theta=0$, we have $iC_x-C_\beta+(D_1)_y=0$. Integrating over a full
period in $y$, we find that $I(z)=\int C(x,\beta,y)\,\dd y$ satisfies
$I_\beta=iI_x$. Hence $I$ is holomorphic.

For $\beta=0$, we have $p=q$, $x=h$ and $\Theta=-2i\,\dd\mu$, where the last
equality is understood as the pullback to the surface $\beta=0$ with coordinates
$(x,y)$. Writing $\dd\mu=J(x,y)\dd x\wedge\dd y$, we obtain $C(x,0,y)=-2iJ(x,y)$. On
each circle $y$ is just a reparametrization, and the height has been translated by a
constant. It follows from~\eqref{basic} that
\[
 I(x)=-2i\int J(x,y)\dd y
      =-2i\int_{\T_T}\frac{|Z_\theta(h_*+x,\theta)|^2}{h_*+x}\dd\theta=-2iT .
\]
In the last integral we have used the notation prior to the translation. The
identity theorem now gives
\begin{equation}\label{fiber}
 I(z)=-2iT\qquad(z\in\mathcal P).
\end{equation}
In obtaining~\eqref{fiber}, we have used analyticity only on the inner side of the limiting circle.

\step{Step 3. Deformation of the surface of integration} Choose $\beta_0$ so small
that the part $|\beta|\le\beta_0$ of the above local branch lies in $\{\chi=1\}$ and
$C_*\beta_0^2<\min(\delta_1/4,\beta_0/4)$. Then choose $\ell<\delta_1/4$ so that
$a+\ell<\beta_0/4$. Up to an error of order $O(e^{-ct})$, we may restrict the
integral $\mathcal I_{00}$ to $|\beta|\le\beta_0$ on this branch. Indeed, on the
remaining part of the support we have $|\beta|\ge\beta_0$. Since $|a-x|\le
a+\ell+C\beta^2$ and $\delta$ is small, it follows that $|a-x|\le|\beta|/2$ there.

Keeping $\beta$ and $y$ fixed, move $x$ from its value at $h=h_0$ to
$h_0-C_*\beta^2$. As $x$ decreases, so does the common height $h$. Since $h\ge
x>-\delta_1/2$, the whole deformation takes place on the inner side. On the two
lateral faces $\beta=\pm\beta_0$, we have $|a-x|\le\beta_0/2$. Apply Stokes' formula
to the closed form $k(P_0)\Theta$. On the deformed surface $z$ is independent of
$y$, so that the term containing $\dd x\wedge\dd\beta$ vanishes. We deduce
from~\eqref{fiber} that
\[
 \mathcal I_{00}=-2iT\int_\gamma k(z)\,\dd z+O(e^{-ct}),\qquad
 \gamma(\beta)=h_0-C_*\beta^2+i\beta,\quad -\beta_0\le\beta\le\beta_0 .
\]
To check the orientation, note that $\dd y_p\wedge\dd y_q=\dd y\wedge\dd\theta$ and
$\partial_\theta\beta<0$. Thus $(\beta,y)$ is the positive order of the parameters.

\step{Step 4. Estimate of the contour integral} At this point the only quantity left
from the given map is the constant $-2iT$. This is crucial since we can now deform a
contour in the complex plane without having to continue the map to $\re z>0$. As $k$
is entire, we may replace $\gamma$ by the vertical segment $a+i[-\beta_0,\beta_0]$
and two horizontal segments. The integrals along the horizontal segments are
exponentially small. The absolute value of the integral along the vertical segment
is bounded by
$C\int_\R|\beta|^4 e^{-t\beta^2/2}\dd\beta=C't^{-5/2}$.
Hence $|\mathcal I_{00}|\le Ct^{-5/2}$.
\end{proof}

Thus the three boundary terms involving $C_1$ in Section~\ref{stokespart} are
$O(t^{-2})$, while the inner boundary term is $O(t^{-5/2})$. Substituting these
estimates into~\eqref{stokes} and dividing by $t$ gives $|Q_t|\le Ct^{-3}$.

\section{The variational equation and the leading term near the diagonal}\label{central}

We now estimate~\eqref{Q} in a different way. Let us first recall a simple fact. If
$f$ is holomorphic in a neighborhood of the closed disk $\{|z|\le r_0\}$, then
taking the average of $f$ on each circle and integrating in the radial variable give
\[
 \frac{\kappa}{\pi}\int_{|z|<r_0}e^{-\kappa |z|^2} f(z)\,\dA_z
       =(1-e^{-\kappa r_0^2})f(0).
\]
If the inner integral in $Q_t$ could be written as such an average, we would be left
with a modulus squared in the outer integral. The difficulty is that the function to
be averaged need not be holomorphic. We shall use the equation for a minimizer to
show that, after multiplication by a suitable exponential factor, this function
satisfies an approximate mean value formula. The Gaussian average is taken at scale
$t^{-1/2}$. We stay a distance $\rho$ in height away from the two ends in order to
estimate the error terms in the variational equation.

\subsection{A local mean value formula for a minimizer}

Fix a minimizer under the assumption~\eqref{threshold}. Let
\[
 \A(\tau)=\{p\in\A_a:d_0(p)\ge\tau,\ d(p)\ge\tau\},\qquad
 g(p)=\left|\tfrac12 F_s(p)+\tfrac14\overline{Z(p)}Z_s(p)\right|^2
        -\tfrac14 d(p)|Z_s(p)|^2 .
\]
For $w=0$ and $h=0$, the expression inside the modulus is $h_s$, whose modulus is
bounded away from zero. In view of~\eqref{small} and $|d|\le2\ell$, we still have
$0<c\le g\le C$ throughout the thin annulus. The expression for $g$ comes from the
quadratic term of $D$ in~\eqref{gaussian} below. Choose $L_0$ sufficiently large and
then $L$ much larger than $L_0$. Set $\lambda_t=L_0 r$. For $p\in\A(\rho)$ and
$|z|\le2\lambda_t$, we have $q=p[z]\in\A(\rho/2)$ and $\chi=1$. Write
\begin{equation}\label{gauge}
 E_p(q)=e^{-t\Psi(q,p)+t\varphi(p)/2},\qquad
 U_p(z)=W(q)\overline{R(q)} E_p(q).
\end{equation}
Then $U_p(0)=v(p)$ and $|U_p(z)|=e^{tD(p,q)/2}|v(q)|$. With this choice $E_p$ is
small away from the outer boundary, and the exponential left in the kernel is a real
Gaussian to leading order (see~\eqref{match}).

\begin{lemma}\label{reprod}
Let $\kappa_p=tg(p)$ and let $0\le\theta\le1$ be a smooth radial function supported
in the unit disk and identically equal to one on the disk of radius $1/2$. If $L_0$
is sufficiently large and $L$ is sufficiently large depending on $L_0$, then
\begin{equation}\label{mean}
 \left\|\int_\C K_p(z)U_p(z)\,\dA_z-v(p)\right\|_{L^2_p(\A(\rho))}
       \le Ct^{-5},\qquad
 K_p(z)=\frac{\kappa_p}{\pi} e^{-\kappa_p|z|^2}\theta(z/\lambda_t).
\end{equation}
\end{lemma}

\begin{proof}
For a local reproducing formula for holomorphic functions we refer
to~\cite[Proposition~2.1]{BBS}. To prove the approximate formula needed here, we use
the variational equation twice, first to estimate the first derivatives and then to
estimate the difference between $U_p(0)$ and a radial average of $U_p$.

\step{Step 1. A first derivative estimate} By~\eqref{energy}, $\|v\|_2\le C$. We claim that
\begin{equation}\label{first}
 \|\nabla v\|_{L^2(\A(\rho/4))}\le C(t+\rho^{-5})\le Ct^3 .
\end{equation}
Take a smooth cut-off function $0\le\eta\le1$ which is one on $\A(\rho/4)$, is
supported in $\A(\rho/8)$ and satisfies $|D^j\eta|\le C_j\rho^{-j}$. Since $d_0$ and
$d$ are uniformly Lipschitz continuous, one can obtain such a function by mollifying
the characteristic function of $\A(3\rho/16)$ at scale $c\rho$. Set $f=\eta^{10}$.
We would like to take $\psi=-\der(fR)$ in~\eqref{EL}.

Let us first justify this choice of the test function. For fixed $t$, integrating by
parts in~\eqref{EL} in the interior of $\{d>0\}$ and taking complex conjugates, we
have
\[
 \mathcal Lw=\der(WR)+tdW|R|^2\bar B,\qquad
 \mathcal L=\sum_{|\alpha|\le5}(-1)^{|\alpha|}D^{2\alpha}.
\]
The symbol of $\mathcal L$ is $\sum_{|\alpha|\le5}\xi^{2\alpha}\ge c(1+|\xi|^{10})$.
If $w\in H^k_{\mathrm{loc}}$ for some $k\ge5$, the right-hand side belongs to
$H^{k-2}_{\mathrm{loc}}$. For a smooth cut-off function $\omega$ compactly supported in a
coordinate chart, $[\mathcal L,\omega]w$ involves derivatives of order at most nine.
Thus $\mathcal L(\omega w)\in H^{k-9}$. Taking the Fourier transform yields $\omega
w\in H^{k+1}$. Iteration gives the desired interior smoothness. We only need this
regularity to justify the test function, so the higher order estimates need not be
uniform in $t$.

Since $\pbar\der=\Delta_s/4$, we have
\[
 4\re\int W\bar R\,\pbar\psi\,\dV=\re\int\nabla(W\bar R)\cdot\nabla(fR)\,\dV.
\]
Keeping the term in which both derivatives fall on $R$ and $\bar R$, and
using the Cauchy--Schwarz inequality for the cross terms together with $|\nabla
W|\le CtW$ and $|\nabla f|\le C\rho^{-1}\sqrt f$, we obtain
\[
 \re\int W\bar R\,\pbar\psi\,\dV
 \ge\tfrac18\int W f|\nabla R|^2\,\dV-C(t^2+\rho^{-2}) .
\]
On the other hand, since $(-\der)^*=\pbar$,
\[
 \langle w,\psi\rangle_5
 =\sum_{|\alpha|\le5}\int
 \overline{D^\alpha(R-R_0)}D^\alpha(fR)\,\dV .
\]
We have $\|R\|_{H^4}\le C$. For $|\alpha|=5$, write
$D^\alpha(fR)=\eta^{10}D^\alpha R+\eta^5G_\alpha$, where $\|G_\alpha\|_2\le
C\rho^{-5}$. Indeed, whenever a derivative falls on $f$, at least a factor $\eta^5$
remains. Using the positive term $\|\eta^5D^\alpha R\|_2^2$ to absorb the cross
terms, we obtain $\re\langle w,\psi\rangle_5\ge-C\rho^{-10}$. The absolute value of
the right-hand side of~\eqref{EL} is bounded by $Ct\|\psi\|_\infty\le
Ct(1+\rho^{-1})$. Hence $\int Wf|\nabla R|^2\,\dV\le C(t^2+\rho^{-10})$, which
implies~\eqref{first}.

\step{Step 2. A local equation} For $\zeta\in C^\infty_c(B_{2\lambda_t})$, take
$\psi(q)=E_p(q)\zeta(s(q)-s(p))$ in~\eqref{EL}, extending it by zero outside the
chosen chart. Since
\[
 \partial_{\bar s(q)}P(q,p)=B(p)R(q),\qquad
 \partial_{\bar s(q)}E_p(q)=t(a-P(q,p))B(p)R(q)E_p(q)
\]
the product rule gives
\begin{align*}
 \int U_p\,\partial_{\bar z}\zeta\,\dA_z
 &=-\langle w,E_p\zeta\rangle_5\\
 &\quad+t\int W(q)|R(q)|^2 E_p(q)\zeta(z)
 \big[d(q)B(q)-(a-P(q,p))B(p)\big]\,\dA_z .
\end{align*}
On this disk $d(q)\ge\rho/2$. It follows from~\eqref{decay} that
\[
 |E_p(q)|=e^{-t\varphi(q)/2+tD(p,q)/2}
 \le t^{-L^2/16+C L_0^2}.
\]
The negative term in the exponent comes from $W(q)^{-1/2}$, and the other term
follows from $|z|\le 2L_0 r$. When we differentiate $E_p\zeta$ up to five times,
each term contains at most one derivative of $F$ or $Z$ of order greater than three.
We estimate this factor in $L^2$ by the uniform $H^5$ bounds for $F,Z$ and
use~\eqref{small} for the remaining factors. Thus, fixing $L_0$ first and then
taking $L$ sufficiently large, we obtain
\begin{equation}\label{weak}
 \left|\int U_p\,\partial_{\bar z}\zeta\,\dA_z\right|
 \le Ct^{5-L^2/16+C L_0^2}\|\zeta\|_{C^5}\le Ct^{-80}\|\zeta\|_{C^5}.
\end{equation}

\step{Step 3. Recovery of the value at the center} Let $m_p=\int K_p\,\dA$. Since
$g\ge c$, we can take $L_0$ so large that $1-m_p=O(t^{-6})$. Let $\nu$ be a smooth
radial probability density supported in the unit disk. Set $\eps=t^{-9}$,
$\nu_\eps(z)=\eps^{-2}\nu(z/\eps)$ and
\[
 f_p=K_p-m_p\nu_\eps,\qquad
 \zeta(z)=\bar z\int_0^1 f_p(\sqrt{\tau}\,z)\,\dd\tau .
\]
We claim that $\zeta$ is an admissible test function in~\eqref{weak}. Indeed, since
$f_p$ is radial with integral zero, we have, for $|z|>\lambda_t$,
\[
 \int_0^1 f_p(\sqrt{\tau}\,z)\,\dd\tau
 =\frac{1}{\pi |z|^2}\int_{|\xi|<|z|} f_p(\xi)\,\dA_\xi=0.
\]
Writing $f_p(z)=F_p(|z|^2)$, we get
$\partial_{\bar z}\zeta=\int_0^1\frac{\dd}{\dd\tau}(\tau F_p(\tau |z|^2))\dd\tau=f_p(z)$.
Differentiating the integral defining $\zeta$ and using $\kappa_p\asymp t$,
$\lambda_t^{-1}\le C\sqrt t$ and $\eps=t^{-9}$, we have
\[
 \|\zeta\|_{C^5}\le C\big(\|K_p\|_{C^5}+\|\nu_\eps\|_{C^5}\big)
 \le C(t^{7/2}+\eps^{-7})\le Ct^{63}.
\]
Substituting this into~\eqref{weak} and noting that $-80+63=-17$, we may replace
$K_p$ in~\eqref{mean} by $m_p\nu_\eps$ at the expense of an error of order
$O(t^{-17})$.

Finally, for $|z|\le\eps$, it follows from~\eqref{gauge} that
$U_p(z)=v(p[z])(1+O(t\eps))$. Integrating along line segments in a finite number of
coordinate charts and using~\eqref{first} and the invariance of area under
translation, we obtain
\[
 \|v(p[z])-v(p)\|_{L^2_p(\A(\rho))}
 \le C|z|\,\|\nabla v\|_{L^2(\A(\rho/4))}\le Ct^3\eps .
\]
Thus the $L^2$ distance between the average with respect to $m_p\nu_\eps$ and $v$ is
$O(t^{-6})$. This finishes the proof of the lemma.
\end{proof}

\subsection{The positive leading term and the error near the outer boundary}

\begin{proof}[Proof of Proposition~\ref{Abound}]
In~\eqref{Q}, write $R(p)\overline{R(q)}=\overline{v(p)}v(q)/\sqrt{W(p)W(q)}$. We
first localize the integral to $q=p[z]$ by inserting the cut-off
$\theta(z/\lambda_t)$. By~\eqref{decay}, the absolute value of the discarded kernel
is bounded by $Ct e^{-ct|p-q|^2}$ on $|p-q|\ge c'\lambda_t$. Taking $L_0$
sufficiently large, we see that its contribution is $O(t^{-5})$. We shall repeatedly
use the elementary estimate
\[
 \sup_p\int t e^{-ct|p-q|^2}\,\dV_q+
 \sup_q\int t e^{-ct|p-q|^2}\,\dV_p\le C .
\]
For any kernel $K$ bounded in absolute value by the above Gaussian, we have
\begin{equation}\label{schur}
 \iint |K(p,q)f(p)f(q)|\,\dV_p\dV_q\le C\|f\|_2^2.
\end{equation}
This is a special case of Schur's test~\cite{Schur}. Here it suffices to use
$2|f(p)f(q)|\le |f(p)|^2+|f(q)|^2$ and integrate in one variable.

\step{Step 1. Estimates near the two ends} Let $B_0(z)=(z-h_0)^8(a-z)^4$. Then
\begin{equation}\label{k2}
 k''(P)=e^{t\Psi}\big[B_0''(P)-2t(a-P)B_0'(P)
                 +(t+t^2(a-P)^2)B_0(P)\big].
\end{equation}
For $d_0(p)<\rho$, we have $|P-h_0|\le C\rho$. Dividing the terms on the right-hand
side of~\eqref{k2} by $t^2 e^{t\Psi}$ and taking absolute values give the bound
\[
 C(t^{-2}\rho^6+t^{-1}\rho^7+t^{-1}\rho^8+\rho^8)\le C'\rho^8 .
\]
Here we have used $t\rho^2\ge1$. Hence \[ \frac{|k''(P)|}{t\sqrt{W(p)W(q)}}\le
C\rho^8 t e^{-ct|z|^2}. \] By~\eqref{schur}, this part contributes
$O(\rho^8)=O(t^{-3})$.

For $d(p)<\rho$, we have $|a-P|\le C\rho$ and the corresponding bound after division
by $t^2 e^{t\Psi}$ is $C(t^{-2}\rho^2+t^{-1}\rho^4+\rho^6)\le C'\rho^6$. Taking $L$
much larger than $L_0$, we have $d(q)\le2\rho$ in this case. Hence the contribution
near the outer boundary is bounded by
\[
 C\rho^6\int_{\{0\le d\le2\rho\}} |v|^2\,\dV
 \le C\rho^6 J_t+C\rho^6 r t^{1/8}\le C\rho^6 J_t+Ct^{-3}.
\]
Here we have used $W\le t^{1/8}$, $\|R\|_\infty\le C$ and $H_h\ge1/2$ on $0\le
d<r/2$. The integral of $b|v|^2$ over the corresponding regions satisfies the same
estimates at the two ends.

\step{Step 2. The leading term in the interior} We first note that $|R(p)|\le
Ct^{-5}$ for $p\in\A(\rho)$. Indeed, $\|R\|_2\le Ct^{-L^2/16}$ on $\A(\rho/2)$. It
suffices to take an average over a disk of radius $t^{-6}$ and use $\|R\|_{C^1}\le
C$. Write $q=p[z]$. Since $Z_{\bar s}=-\lambda R$, we have
\[
 \xi=\left(\tfrac12 F_s(p)+\tfrac14\overline{Z(p)}Z_s(p)\right)z
       +B(p)R(p)\bar z+O(|z|^2),\quad
 Z(q)-Z(p)=Z_s(p)z-\lambda R(p)\bar z+O(|z|^2).
\]
Substituting into~\eqref{Dformula} gives
\begin{equation}\label{gaussian}
 D(p,q)=g(p)|z|^2+O\big(|z|^3+t^{-5}|z|^2\big),\qquad
 tD(p,q)=\kappa_p|z|^2+o(1).
\end{equation}
In the last equality we have used $t\lambda_t^3=o(1)$. Here and below $o(1)$ is
uniform in $p,q,a$ and in the choice of the minimizer. Since $P=H(p)+O(\lambda_t)$
and $|P-h_0|,|a-P|\ge\rho/2$, it follows from~\eqref{k2} that
\[
 k''(P)=t^2 e^{t\Psi} b(p)(1+\delta_t(p,q)),\qquad
 |\delta_t|\le C\left(\frac{L_0}{L}+\frac{1}{t\rho^2}+\frac{1}{t^2\rho^4}\right).
\]
To see the relative error, write the leading coefficient as $(P-h_0)^8(a-P)^6$. Each
factor differs from its value at $P=H(p)$ by a relative error of order
$O(\lambda_t/\rho)$. Differentiating $B_0$ once or twice costs at most a factor
$C/\rho$ or $C/\rho^2$, respectively. This gives the above bound with $C$
independent of $L_0,L$. Now $\Psi(q,p)=\overline{\Psi(p,q)}$ yields the exact
identity
\begin{equation}\label{match}
 e^{t\Psi(p,q)-t(\varphi(p)+\varphi(q))/2}v(q)=e^{-tD(p,q)}U_p(z).
\end{equation}
Thus the oscillation is included in $U_p$, and $e^{-tD}$ is real and positive. In
view of~\eqref{gaussian}, the leading term of the interior integral is
\[
 \int_{\A(\rho)}\frac{\pi b(p)}{g(p)}\overline{v(p)}
       \left(\int K_p(z)U_p(z)\,\dA_z\right)\dV_p
 =\int_{\A(\rho)}\frac{\pi b}{g}|v|^2\,\dV+O(t^{-5}),
\]
where we have used~\eqref{mean} in Lemma~\ref{reprod}. To estimate the relative
error, observe that $b(p)\le C b(q)$ and
$e^{-\kappa_p|z|^2}|U_p(z)|\le C e^{-ct|z|^2}|v(q)|$. The former follows from
$d_0(p),d(p)\ge\rho$ and $|z|\le\lambda_t$, and the latter from
$|U_p(z)|=e^{tD/2}|v(q)|$ and~\eqref{gaussian}. Applying~\eqref{schur} to $\sqrt
b\,|v|$, we see that the error is bounded by $(CL_0/L+o(1))A_t$.

Choose $c_0>0$ such that $\pi/g\ge c_0$ for all minimizers and all $a$ under
consideration. Fix $L_0$ by the Gaussian tail estimates and then take $L$ so large
that $CL_0/L<c_0/4$. Adding back the integrals of $b|v|^2$ near the two ends, we
obtain, for $t$ sufficiently large,
\[
 \tfrac12 c_0 A_t\le |Q_t|+C(t^{-3}+\rho^6J_t).
\]
This together with Lemma~\ref{upper} gives~\eqref{key}.
\end{proof}

\section{Estimates at the two ends and analytic continuation}\label{cross}

Since $b$ vanishes at both ends, \eqref{key} does not directly control the energy on
the whole annulus. At the inner end we are on the original surface, where $R=\pbar
w$, and we can use the zero trace of $w$. The estimate at the outer end will depend
on how we choose $a$ as a function of $t$.

\subsection{A weighted estimate near the inner boundary}

\begin{lemma}\label{inner}
Under the assumption~\eqref{threshold}, every minimizer satisfies
\begin{equation}\label{inner-bound}
 \int_{\{h\le-3\ell/4\}} W|R|^2\,\dV\le Ct A_t+Ce^{-ct}.
\end{equation}
\end{lemma}

\begin{proof}
Let $\eta(h)$ be a smooth function such that $\eta=0$ for $h\le-3\ell/4$,
$0\le\eta''\le1/4$ everywhere and $\eta''=1/4$ for $h\ge-2\ell/3$. Take a smooth
function $0\le\zeta(h)\le1$ equal to one for $h\le-\ell/10$ and zero for
$h\ge-\ell/20$. Set
\[
 \chi_0=\zeta^2e^{-t\eta},\qquad I_t=\int_\A\chi_0 W|R|^2\,\dV,\qquad
 \varrho=\varphi-\eta .
\]
On $\supp\zeta$ we have $H<0$ and $W=e^{t\varphi}$. We first note that
\[
\varrho\le-c\ell^2\quad\text{on }\supp\zeta',\qquad
\varrho_{s\bar s}\ge c>0\quad\text{on }\supp\zeta.
\]
Indeed, on $\supp\zeta'$ we have $\eta\ge(h+2\ell/3)^2/8$ and
$\varphi\le(11\ell/100+C\ell^2\eps_0)^2/2$. On $\supp\zeta$ it follows
from~\eqref{small} that
\[
 \varrho_{s\bar s}=|H_s|^2-\eta''|h_s|^2-dH_{s\bar s}-\eta' h_{s\bar s}
 \ge \tfrac34|h_s|^2-O(\ell).
\]

We shall use a one-variable version of H\"ormander's weighted estimate~\cite{HormL}
(see also~\cite[Section~2.4]{HLSZ}). To make clear the sign of the weight, let
$P=\pbar$ in $L^2(e^{t\varrho}\dV)$. Integration by parts gives
$P^*=-\der-t\varrho_s$, whence $P^*P-PP^*=t\varrho_{s\bar s}$. Integrating first for
compactly supported smooth functions and then arguing by density, we obtain, for
$f\in H^1_0$,
\[
 \int e^{t\varrho}|\pbar f|^2\,\dV
 =\int e^{t\varrho}|\der f+t\varrho_s f|^2\,\dV
   +t\int e^{t\varrho}\varrho_{s\bar s}|f|^2\,\dV .
\]
Take $f=\zeta w$. Dropping the first term on the right-hand side and using
$|\pbar(\zeta w)|^2\le2\zeta^2|\pbar w|^2+2|w|^2|\pbar\zeta|^2$ on the left-hand
side, we deduce from $R=\pbar w$ on $\supp\zeta$ and the exponential decay on
$\supp\zeta'$ that
\begin{equation}\label{w-inner}
 t\int\chi_0 W |w|^2\,\dV\le C I_t+Ce^{-ct}.
\end{equation}
Next, taking $\psi=\chi_0 w$ in~\eqref{EL}, we have
\begin{equation}\label{I}
 I_t\le-\re\langle w,\chi_0 w\rangle_5+
 \left|\int W\bar R w\,\pbar\chi_0\,\dV\right|
 +Ct\int\chi_0 W|R|^2|w|\,\dV .
\end{equation}

We estimate the three terms on the right-hand side separately. In the first term,
the part where no derivative falls on $\chi_0$ is nonpositive. Take $\delta'>0$ so
small that $\zeta=1$ and $\varrho\ge c_\ell>0$ on $\{\eta\le2\delta'\}$.
By~\eqref{w-inner} and $I_t\le C$, the $L^2$ norm of $w$ on this set is
exponentially small. Let $\omega$ be a fixed smooth function supported in
$\{\eta<2\delta'\}$ and equal to one on $\{\eta\le\delta'\}$. Extending $\omega w$
by zero across $h=h_0$ and using the Fourier transform and H\"older's inequality in
fixed coordinate charts, we get
\[
 \|\omega w\|_{H^4}\le C\|\omega w\|_{L^2}^{1/5}\|\omega w\|_{H^5}^{4/5}\le Ce^{-c't}.
\]
Whenever a derivative falls on $\chi_0$, at most four derivatives fall on the second
$w$ in the product. The above exponential bound thus absorbs all the powers of $t$
arising from differentiation of $\chi_0$. On the remaining region all derivatives of
$\chi_0$ up to order five are exponentially small. Hence the first term is bounded
from above by $Ce^{-ct}$.

In the second term the part containing $\zeta'$ is exponentially small. The
remaining part is supported in $-3\ell/4\le h\le-\ell/20$, where $b\ge c_\ell>0$
by~\eqref{small}. Therefore, by~\eqref{w-inner}, the second term is bounded by
\[
 Ct A_t^{1/2}\left(\int\chi_0 W|w|^2\,\dV\right)^{1/2}
 +Ce^{-ct}\le\tfrac14 I_t+Ct A_t+Ce^{-c't}.
\]
Finally, $W\ge e^{ct}$ for $h\le-\ell/30$. For $p\in\supp\zeta$, averaging over a
disk of radius $\delta_t$ centered at $p$ and using the energy bound and the uniform
$C^1$ bound for $R$, we get $|R(p)|\le C(\delta_t+\delta_t^{-1}e^{-ct/2})$. Near the
inner boundary we take the intersection of the disk with the annulus. Choosing
$\delta_t=e^{-ct/4}$ gives $\sup_{\supp\zeta}|R|\le Ce^{-c't}$. It follows
from~\eqref{w-inner} and the Cauchy--Schwarz inequality that the last term
in~\eqref{I} is at most $I_t/4+Ce^{-c't}$. Combining these estimates yields $I_t\le
Ct A_t+Ce^{-c't}$. This proves~\eqref{inner-bound} since $\chi_0=1$ on
$\{h\le-3\ell/4\}$.
\end{proof}

\subsection{Choice of the outer height and growth of the minimum energy}

Take $D_*>8L$ and let
\begin{equation}\label{outer}
 a(t)=a_\infty+D_* r(t),\qquad r(t)=\sqrt{\frac{\log t}{t}} .
\end{equation}
The positive constant $a_\infty$ will be specified later. The reason for moving the
outer boundary inwards is that the weight will then decrease with $t$ in a thin
layer near $H=a(t)$. This will enable us to absorb the term involving $J_t$
in~\eqref{key}.

Suppose for the moment that $t$ is sufficiently large, $a(t)\le\ell/100$ and
$e(t):=e(t,a(t))<\eps_0^2/2$. Let $w_t$ be any minimizer. Differentiating with
respect to $t$ with $w_t$ held fixed, we get
\[
 \frac{\dd}{\dd t}\log W
   =\frac{d_+}{2}\left[d_+-D_*\left(1-\frac1{\log t}\right)r\right] .
\]
On $r/2\le d\le2\rho$, the right-hand side is at most $-D_*r^2/16$. The derivative
can be positive only when $d>D_*r/2>\rho$. In this region, we
use~\eqref{inner-bound} of Lemma~\ref{inner} if $h\le-3\ell/4$. Otherwise
$d_0\ge\ell/8$ and hence $d^2\le C\rho^{-4}b$. Writing $E_t=E_{t,a(t)}$ and
using~\eqref{key}, we obtain
\begin{align}
 \partial_t E_t(w_t)
 &\le C(t+\rho^{-4}) A_t+Ce^{-ct}-\tfrac1{16}D_*r^2 J_t \notag\\
 &\le \frac{C}{t(\log t)^2}
       +\left(C L^2-\tfrac1{16}D_*\right)r^2 J_t .\label{cancel}
\end{align}
In the second inequality of~\eqref{cancel}, we have used $t\le\rho^{-4}$,
$\rho^{-4}t^{-3}=L^{-4}/(t(\log t)^2)$ and $\rho^{-4}\rho^6=L^2r^2$. Since all the
preceding estimates are uniform in $a$, the constant $C$ is independent of $D_*$ and
$a_\infty$. Fix $D_*$ so large that the last term is nonpositive. The resulting
upper bound is integrable at infinity.

On any compact interval of $t$, the Lipschitz constant of $E_t(w)$ with respect to
$t$ is bounded uniformly for $w\in\mathcal B$. Thus $e(t)$ is locally absolutely
continuous. Since
$e(t+\epsilon)-e(t)\le E_{t+\epsilon}(w_t)-E_t(w_t)$ for $\epsilon>0$, we have, for
almost every $t$ as long as~\eqref{threshold} holds,
\begin{equation}\label{diffe}
 e'(t)\le\frac{C}{t(\log t)^2}.
\end{equation}
Notice that this argument does not require a continuous choice of $w_t$ in $t$.

Let us specify the order in which the constants are chosen. First fix
$\eps_0,\delta$ and then take $\ell$ small enough that the preceding geometric
estimates hold and $\int_{0<h<\ell}|R_0|^2\,\dV<\eps_0^2/16$. Next, fix $L_0$ by the
Gaussian tail bound in~\eqref{decay} so that the cut-off error in~\eqref{mean} and
the part of~\eqref{Q} away from the diagonal satisfy the required estimates. Then
choose $L$ large enough for~\eqref{weak} to hold and for the relative error in
Proposition~\ref{Abound} to be absorbed. The constants in~\eqref{key}
and~\eqref{inner-bound} are now fixed. Finally choose $D_*$ so that the coefficient
of $J_t$ on the right-hand side of~\eqref{cancel} is nonpositive. For $t_0$
sufficiently large, set
\[
 a_\infty=D_* r(t_0),\qquad a(t_0)=2D_*r(t_0)\le\ell/100 .
\]
To estimate the initial energy, take $w=0$. Then $H=h$, $R_0=0$ on $h\le0$ and $W=1$
on $h\ge a(t_0)$. In the intervening layer we have $W\le t_0^{2D_*^2}$
by~\eqref{outer}. Fix an integer $j>2D_*^2$. By~\eqref{flat},
\[
 \int_{0<h<a(t_0)} W|R_0|^2\,\dV
 \le C_j t_0^{2D_*^2}\big(2D_*r(t_0)\big)^{2j+1}=o(1) \qquad(t_0\to\infty).
\]
We can therefore choose $t_0$ so large that $e(t_0)<\eps_0^2/4$ and $C/\log
t_0<\eps_0^2/8$. If $e$ reached $\eps_0^2/2$ for the first time at some $t>t_0$,
integrating~\eqref{diffe} up to this time would give $e(t)\le e(t_0)+C/\log
t_0<3\eps_0^2/8$, a contradiction. Hence~\eqref{threshold} holds for all $t\ge t_0$.

\subsection{Passage to the limit and agreement with the given map}

\begin{proof}[Proof of Lemma~\ref{collar}]

Along a sequence $t\to\infty$, $w_t$ converges to some $w_*$ weakly in $H^5_0$ and
strongly in $C^2$. Denote by $F_*,Z_*,H_*$ the functions in~\eqref{variation-X}
corresponding to $w_*$. For any compact set $E\Subset\A$ contained in
$\{H_*<a_\infty\}$, we have $a(t)-H(w_t)\ge c_E>0$ on $E$ for all sufficiently large
$t$. Hence
\[
 \int_E|\pbar(F_0+w_t)|^2\,\dV\le e^{-tc_E^2/2}e(t)\longrightarrow0 .
\]
Thus $F_*$ and $Z_*$ are holomorphic in $\{H_*<a_\infty\}$ and $Z_*+\lambda F_*=s$
implies that $(Z_*,F_*)$ is an immersion.

Since $(H_*)_h\ge1/2$, this subannulus is of the form $h_0<h<h_1(y)$. Its
intersection with the original annulus $h_0<h<0$ is connected and contains a full
annulus next to the inner boundary. On this intersection $w_*$ is holomorphic. Its
extension by zero across $h=h_0$ is still $C^1$ and satisfies the Cauchy--Riemann
equations. By the identity theorem, $w_*=0$ throughout the intersection. If
$h_1(y)\le0$ for some $y$, then, by continuity, $a_\infty=H_*(h_1(y),y)=h_1(y)\le0$,
a contradiction. Hence $h_1(y)>0$ for all $y$.

Adding $h_*$ back to the second component, we obtain the desired extension on both
sides of the limiting circle. The differential of the height is nowhere zero since
$(H_*)_h\ge1/2$. On the inner side, $s$ is a holomorphic local coordinate for the
original map, so the complex structure there is unchanged.
\end{proof}

This completes the continuation argument used in Section~\ref{endfinite}. The
solution of~\eqref{system} now exists for all $h>0$. In what follows we return to
the original height $h$ and the notation of Section~\ref{param}. It remains to prove
that $Z$ is one-to-one.

\section{Properness and degree of the projection}\label{proper}

From now on we shall only use the equations and local coordinates in
Section~\ref{param} and the fact that $h_*=\infty$ in~\eqref{infty}. Denote by
$\Sigma$ the topological plane obtained by adding the center $o$ to the lower end of
$(0,\infty)\times\T_T$. Our aim is to show that $Z\colon\Sigma\to\C$ is one-to-one
and onto. We first have to rule out the possibility that $h$ tends to infinity while
$Z$ stays in a bounded set. The lower bound for the maximum of $|Z|$
in~\eqref{growth} alone does not rule this out.

\subsection{An estimate with a logarithmic cut-off function}

Logarithmic cut-off functions are often used in two-dimensional capacity estimates
to make the Dirichlet integral small (see, for instance,~\cite{Grigoryan}). In our
case the height coordinate gives a simple formula for this integral. For a
real-valued function $v$, let $\mathcal E(v)=\int_\Sigma\dd v\wedge\dc v$. In any of
the local coordinates in Section~\ref{charts}, the integrand is $|\nabla v|^2\dA$.
For $v=\chi(h)$ we have
\begin{equation}\label{capacity}
 \mathcal E(\chi)=T\int_0^\infty h|\chi'(h)|^2\dd h .
\end{equation}
Indeed, $\dd h\wedge\dc h=h\dd h\wedge\dd\theta$ and~\eqref{capacity} follows by
integration in $\theta$.
Let $L=\log(1+|Z|^2)$. A direct computation gives
\begin{equation}\label{sph}
 L\ge0,\qquad \dd\dc L=\frac{4\dd\mu}{(1+|Z|^2)^2}.
\end{equation}
Note that~\eqref{sph} holds even at the branch points. In a local coordinate $s$,
$\Delta_s\log(1+|Z|^2)=4|Z_s|^2/(1+|Z|^2)^2$ and $\dd\mu=|Z_s|^2\dA_s$. The
advantage of choosing $L$ is that it grows only logarithmically and $\dd\dc L$ is
precisely the pullback of the spherical area element.
For $R>2$, let $\chi_R$ be equal to one on $h\le R$, zero on $h\ge R^2$ and
$\log(R^2/h)/\log R$ in between. Then $\mathcal E(\chi_R)=T/\log R$.
By~\eqref{growth}, $L\le C\log R$ on $\supp\chi_R$.

Multiplying~\eqref{sph} by $\chi_R^2 L$ and integrating by parts, we obtain, in view
of $\dd\dc L\ge0$,
\[
 I_R:=\int_\Sigma\chi_R^2\,\dd L\wedge\dc L
 \le 2\sup_{\supp\chi_R} L\ \mathcal E(\chi_R)^{1/2}I_R^{1/2}.
\]
Thus $I_R\le C\log R$. Taking $\chi_R^2$ as a test function in~\eqref{sph} gives
\[
 \int_{D_R}\dd\dc L\le \int_\Sigma\chi_R^2\dd\dc L
 \le 2\mathcal E(\chi_R)^{1/2}I_R^{1/2}\le C .
\]
The above integrations by parts can also be justified by smoothing out the cut-off
function and passing to the limit. Letting $R\to\infty$, we conclude that
\begin{equation}\label{finite}
 \int_\Sigma\frac{\dd\mu}{(1+|Z|^2)^2}<\infty .
\end{equation}

\subsection{Properness of the projection}

Set $\ell(h)=\int_{\T_T}|Z_\theta|/(1+|Z|^2)\,\dd\theta$. By the Cauchy--Schwarz inequality,
\[
 \int_1^\infty \ell(h)^2\frac{\dd h}{h}
 \le T\int_\Sigma\frac{\dd\mu}{(1+|Z|^2)^2}<\infty .
\]
Hence there exists a strictly increasing sequence $h_j\to\infty$ such that
$\ell(h_j)\to0$. On each circle, $|\partial_\theta(\arctan|Z|)|\le
|Z_\theta|/(1+|Z|^2)$ almost everywhere. Thus the oscillation of $\arctan|Z|$ is
bounded by $\ell(h)$. This together with the lower bound in~\eqref{growth} implies
that
\[
 \min_\theta |Z(h_j,\theta)|\longrightarrow\infty .
\]

Fix $r>0$. For all sufficiently large $j$, both boundary circles of the compact
annulus $\{h_j\le h\le h_{j+1}\}$ are mapped outside $\overline B_r$. We claim that
if the image of this annulus meets $B_r$, it contains the whole disk $B_r$. Indeed,
the intersection of the image with $B_r$ is relatively closed in $B_r$ by
compactness and relatively open since $Z$ is an open map and the boundary circles
are mapped outside $\overline B_r$. By the area formula with
multiplicity~\cite[Section~3.3]{EG}, each such annulus contributes at least
$\int_{B_r}(1+|z|^2)^{-2}\dA_z>0$ to the integral in~\eqref{finite}. There can be
only finitely many of them. Since $r$ is arbitrary, we have proved that
\begin{equation}\label{properres}
 \lim_{h\to\infty}\ \min_\theta |Z(h,\theta)|=\infty .
\end{equation}
Hence $Z$ is proper, i.e., the preimage of any compact set is compact. In
particular, $Z(\Sigma)$ is both open and closed in $\C$, so $Z(\Sigma)=\C$.

\subsection{The degree and the preimage of a large circle}\label{degree}

By~\eqref{localpower} and the properness of $Z$, each $z$ has finitely many
preimages and their number, counted with local multiplicities, is constant in a
neighborhood of $z$. Indeed, take disjoint coordinate neighborhoods of all the
preimages in which~\eqref{localpower} holds. After shrinking the neighborhood of
$z$, there can be no other preimages, since otherwise we could pass to a limit by
properness and obtain a contradiction. Thus the number of preimages counted with
multiplicity is a constant $d\ge1$.

We shall also need the fact that outside a sufficiently large disk there are no
branch values and that a single turn around a large circle permutes the $d$
preimages cyclically. We give an elementary counting argument. Take $R$ large so
that $\{|z|=R\}$ contains no branch value. Since there are only finitely many branch
points in each compact subset of $\Sigma$ and $Z$ is proper, we can take such $R$
arbitrarily large. Each component of $Z^{-1}(B_R)$ is mapped onto $B_R$ and hence
contains a preimage of $0$. Join the preimages of $0$ by finitely many paths. Once
$R$ is so large that $B_R$ contains the images of all these paths, $Z^{-1}(B_R)$ is
connected.

If $\{|Z|>R\}$ had a relatively compact component, $|Z|$ would attain a maximum
greater than $R$ in its interior, contrary to the maximum principle. On the other
hand, by~\eqref{properres}, $\{|Z|>R\}$ contains $\{h>H\}$ for $H$ sufficiently
large. Thus it is also connected. By regularity and compactness, $\{|Z|=R\}$
consists of finitely many pairwise disjoint simple closed curves. Each additional
curve increases the number of components of the complement in the plane by one.
Since both $\{|Z|<R\}$ and $\{|Z|>R\}$ are connected, there is only one such curve.
Hence $Z^{-1}(\overline B_R)$ is a closed topological disk.

Triangulate the target disk with all branch values among the vertices. On lifting
the triangulation, the numbers of faces and edges are multiplied by $d$, while the
number of vertices is multiplied by $d$ and then reduced by $\sum_p(m_p-1)$, where
$m_p$ is the local degree in~\eqref{localpower}. Comparing the Euler characteristics
of the two disks gives
\[
 1=d-\sum_{|Z(p)|<R}(m_p-1).
\]
This is the Riemann--Hurwitz count for surfaces with boundary
(see~\cite[Section~7.2.1]{Donaldson} for the formula on closed surfaces). Letting
$R\to\infty$, we see that the sum of $m_p-1$ over all branch points is $d-1$. Thus
every sufficiently large circle avoids the branch values and its preimage is a
single circle.

To see why one has to go around the target circle $d$ times before a lift returns to
its starting point, traverse the preimage circle once in the positive direction.
Since $Z$ is locally invertible along this circle and preserves orientation, its
argument increases strictly by a total of $2\pi d$. Each increase of $2\pi$ brings
us to the next preimage of the same point. The local inverses can also be continued
uniquely along radial segments in the exterior, since properness prevents a lift
from escaping to infinity at a finite radius.

\section{Injectivity of the projection and the proof of the main theorem}\label{global}

\subsection{The average of the heights is a quadratic polynomial}

We first average the heights over the preimages of a point to obtain a single-valued function in the physical plane. The following Liouville-type lemma is an immediate consequence of the mean value property. We refer to~\cite{ABR} for the interior estimates for harmonic functions.

\begin{lemma}\label{liouville}
Let $Q$ be a nonnegative solution of $\Delta Q=1$ in $\R^2$. Then $Q$ is a quadratic polynomial. If, in addition, $Q(x)\to\infty$ as $|x|\to\infty$, its quadratic part
is positive definite.
\end{lemma}
\begin{proof}
Set $H=Q-|x|^2/4$. By the mean value property of harmonic functions,
\[
 \frac{1}{|B_R|}\int_{B_R}|H|
 \le\frac{1}{|B_R|}\int_{B_R}(Q+|x|^2/4)=Q(0)+R^2/4 .
\]
Take a nonnegative radial function $\eta\in C^\infty_c(B_{1/2})$ with integral one and set $\eta_R(x)=R^{-2}\eta(x/R)$. By the mean value property on circles, $H=H*\eta_R$. Hence
\[
 \sup_{B_{R/2}}|D^3H|
 \le \|D^3\eta_R\|_\infty \int_{B_R}|H|
 \le CR^{-3}(Q(0)+R^2/4).
\]
Letting $R\to\infty$ gives $D^3H=0$. The last assertion follows by restricting $Q$ to straight lines.
\end{proof}

For each $z$, denote by $u_1(z),\ldots,u_d(z)$ the values of $h$ on $Z^{-1}(z)$, counted with multiplicity. Here the branches are numbered only locally. Let
\[
 Q(z)=\frac1d\sum_{j=1}^d u_j(z),\qquad v_j(z)=u_j(z)-Q(z).
\]
Away from the branch values we have $\Delta u_j=1$ by~\eqref{pair}. Let us check directly that $Q-|z|^2/4$ is harmonic also at the branch values. In the local coordinate of~\eqref{localpower}, write $F(\zeta)=\sum_{k\ge0}a_k\zeta^k$ and set $\omega=e^{2\pi i/m}$. The sum of the $m$ values of $F$ coming from this chart is
given by
\[
 \sum_{\nu=0}^{m-1} F(\omega^\nu\zeta)
   =m\sum_{j\ge0}a_{jm}(z-Z(p))^j .
\]
Taking real parts and summing over the charts, we obtain a harmonic expansion of
$dQ-d|z|^2/4$ near the branch value. The constant term also shows why it is
necessary to count each preimage with its local multiplicity. Clearly $Q\ge0$.
Moreover, $u_j(z)\ge |z|^2/T^2$ by~\eqref{growth}. It follows from
Lemma~\ref{liouville} that
\begin{equation}\label{quad}
 Q(z)=q+Q_2(z-z_0),\quad q\ge0,\qquad
Q_2\ \text{is a positive definite quadratic form}.
\end{equation}
Set $C_Q=|\{Q_2<1\}|$. Note that $0\le u_j\le dQ$ and $\sum_jv_j=0$.

\subsection{Two missing terms in the harmonic expansion at infinity}

Let $(r,\phi)$ be polar coordinates in the physical plane outside a sufficiently
large disk. In view of Section~\ref{degree}, following one branch continuously as
$\phi$ increases, we can represent all the $v_j$ by a single function $v(r,\phi)$ of
period $2\pi d$ in $\phi$. It satisfies
\begin{equation}\label{exterior}
 v_{rr}+r^{-1}v_r+r^{-2}v_{\phi\phi}=0,\qquad
 |v|\le C(1+r^2),\qquad
 \sum_{j=0}^{d-1}v(r,\phi+2\pi j)=0 .
\end{equation}
The last equality implies that the Fourier coefficients with indices divisible by
$d$ vanish. In particular, the zero mode and the terms of linear and quadratic
growth are absent.

Indeed, if $c_k(r)$ is the Fourier coefficient corresponding to $e^{ik\phi/d}$,
summing the translates multiplies it by $\sum_{j=0}^{d-1}e^{2\pi i kj/d}$, which is
$d$ whenever $d\mid k$. On the other hand, by~\eqref{exterior}, each coefficient
satisfies
\[
 r^2c_k''+rc_k'-(k/d)^2c_k=0.
\]
The change of variables $r=e^\tau$ reduces this to an equation with constant
coefficients. This is the usual derivation of the harmonic expansion in an annulus
(see~\cite[Chapter~10]{ABR}). More precisely, the zero mode may contain $1$ and
$\log r$, while the radial coefficient of a nonzero mode $e^{ik\phi/d}$ is $a_k
r^{|k|/d}+b_k r^{-|k|/d}$ with $a_k,b_k$ independent of $r$. The quadratic growth
bound rules out the growing terms with $|k|>2d$, and the condition that the sum
vanishes rules out $k=0,\pm d,\pm 2d$. Consequently,
\begin{equation}\label{modes}
 v(r,\phi)=
 \sum_{\substack{1\le k<2d\\ k\ne d}}
 r^{k/d}\big(a_k\cos(k\phi/d)+b_k\sin(k\phi/d)\big)+O(r^{-1/d}) .
\end{equation}
Here we have relabeled the real coefficients as $a_k,b_k$. The remainder is uniform
in $\phi$. Indeed, after subtracting the finitely many growing terms, the remaining
smooth function on a fixed large circle has absolutely summable Fourier
coefficients, and each nonzero mode decays at least as fast as $r^{-1/d}$.

\subsection{Truncated second moments of the heights}

Set
\[
 V(R)=\int_{|z|<R}\sum_{j=1}^d v_j(z)^2\,\dA_z .
\]
Outside a sufficiently large disk we have
\[
 \int_0^{2\pi}\sum_{j=1}^d v_j(r,\phi)^2\dd\phi
    =\int_0^{2\pi d}v(r,\phi)^2\dd\phi .
\]
By~\eqref{modes}, all the growth exponents are strictly less than two. Thus
$V(R)=o(R^6)$. For the proof of Theorem~\ref{main}, it is important to observe that
\begin{equation}\label{gap}
 V(R)=O(R^4)\quad\Longrightarrow\quad V(R)=o(R^4).
\end{equation}
Indeed, if a growing term with $k>d$ had a nonzero coefficient, projecting onto this
Fourier mode and integrating over $R/2<r<R$ would give $V(R)\ge cR^{2+2k/d}$ for $R$
large, since the decaying term of the same frequency can be absorbed. This
contradicts $V(R)=O(R^4)$. All the remaining growth exponents are strictly less than
one, which proves~\eqref{gap}.

We now relate $V(R)$ to the distribution of the heights. If $u_j<s$ for all $j$, then
$\sum_j(s-u_j)_+=d(s-Q)_+$. This identity tells us nothing about how much the
heights differ. Squaring before summation, however, we have
\[
 \sum_{j=1}^d(s-u_j)^2-d(s-Q)^2=\sum_{j=1}^d v_j^2 .
\]
When only some of the heights are below $s$, we shall use convexity to estimate the
error due to truncation.

For $s>0$, let $\psi_s(t)=(s-t)_+^2$, where $r_+=\max(r,0)$, and consider the nonnegative quantity
\[
 E(s)=\int_{\C}\left(\sum_{j=1}^d\psi_s(u_j)-d\psi_s(Q)\right)\dA .
\]
For any continuous function $f$ with compact support, the area formula with
multiplicity and~\eqref{basic} give
\[
 \int_{\C}\sum_{j=1}^d f(u_j(z))\,\dA_z
 =\int_\Sigma f(h)\dd\mu=T\int_0^\infty f(h)\dd h .
\]
Also, by~\eqref{quad}, $|\{Q<t\}|=C_Q(t-q)_+$. Taking a continuous function of
compact support which agrees with $\psi_s$ on $[0,\infty)$ in the above identity, we
obtain, for $s>q$,
\begin{equation}\label{poly}
 E(s)=T\int_0^s(s-t)^2\dd t-dC_Q\int_q^s(s-t)^2\dd t
 =\frac{Ts^3-dC_Q(s-q)^3}{3}.
\end{equation}
On the other hand, $\psi_s$ is convex and its derivative is Lipschitz continuous
with Lipschitz constant two. Hence
\[
 0\le \psi_s(u_j)-\psi_s(Q)-\psi_s'(Q)v_j\le v_j^2 .
\]
If $Q\le s/d$, then $u_j\le dQ\le s$ and equality holds on the right. If $|z|>T\sqrt
s$, then $Q,u_j>s$ and equality holds on the left. Summing over $j$, we see that the
linear terms cancel since $\sum_jv_j=0$. By~\eqref{quad}, there exists $c>0$ such
that $Q\le s/d$ on $|z|<c\sqrt s$ for all sufficiently large $s$. Thus
\begin{equation}\label{sandwich}
 V(c\sqrt s)\le E(s)\le V(T\sqrt s).
\end{equation}

We shall use~\eqref{sandwich} twice. First, since $V(R)=o(R^6)$, we have
$E(s)=o(s^3)$. Comparing the coefficients of $s^3$ in~\eqref{poly} gives $T=dC_Q$.
Hence
\[
 E(s)=dC_Q\left(qs^2-q^2s+\frac{q^3}{3}\right)=O(s^2).
\]
Taking $s=R^2/c^2$ in the first inequality of~\eqref{sandwich}, we get
$V(R)=O(R^4)$. By~\eqref{gap}, this improves to $V(R)=o(R^4)$. Going back to the
second inequality of~\eqref{sandwich} yields $E(s)=o(s^2)$. Since the coefficient of
$s^2$ in~\eqref{poly} is $dC_Qq$, we have $q=0$. With $T=dC_Q$ and $q=0$, the
right-hand side of~\eqref{poly} vanishes identically. It follows again
from~\eqref{sandwich} that $V(R)=0$ for every $R$. This proves that
\begin{equation}\label{single}
h=Q\circ Z\qquad\text{on }\Sigma.
\end{equation}
Indeed, the branches are continuous near any regular value, so the vanishing of the
integral of the squares implies pointwise equality there. By continuity on the
parameter space the equality extends to every preimage of a branch value.

\subsection{Determination of the domain}\label{endproof}

\begin{proof}[Proof of Theorem~\ref{main}]
By~\eqref{single} and $q=0$, every point in $Z^{-1}(z_0)$ has height zero. The only
such point in $\Sigma$ is the center $o$. Since $Z(o)=0$, we have $z_0=0$. Near $o$,
$Z$ is the identity in the original physical coordinates and hence has local degree
one. Counting the preimages of $0$, we conclude that $d=1$. Thus $Z$ maps $\Sigma$
bijectively onto the whole plane and, by~\eqref{localpower}, its differential is
everywhere invertible.

Let us return to the torsion function. For $0<h<M_0$, $Z(h,\cdot)$ parametrizes the
level curve $\Gamma_h$ in $\Omega$. Adding the center, we have $Z(D_{M_0})=\Omega$.
In view of~\eqref{single} and the bijectivity of $Z$,
\[
 \Omega=Z(\{h<M_0\})=\{x\in\R^2:Q(x)<M_0\},\qquad
 w(x)=M_0-Q(x)\quad(x\in\Omega).
\]
By~\eqref{quad} and $\Delta Q=1$, we have $Q(x)=x^{\mathsf T}Bx/2$, where $B$ is a
positive definite symmetric matrix of trace one. Therefore
\[
 \Omega=\{x\in\R^2:x^{\mathsf T}Bx<2M_0\}
\]
is an ellipse. Diagonalizing $B$ by an orthogonal change of coordinates gives~\eqref{model}.
\end{proof}

\medskip

\noindent {\bf Acknowledgments.}
Juncheng Wei was supported by the National Key R$\&$D Program of China 2022YFA1005602 and the Hong Kong General Research Fund “On Fujita equation in critical or supercritical regime”. Weicheng Zhan was supported by NNSF of China (Grant No. 12571126).
J. Wei thanks Professor Slim Ibrahim for suggesting this problem and useful discussions.

\medskip

\noindent {\bf Disclosure of AI use.} 
This project began in January 2026. The authors obtained the rigidity result for biaxially symmetric domains in April 2026 without the use of LLMs. That argument relies on the identity $|\{u>\max u-s\}|=Ts$ for the torsion function $u$, from which the recurrence relation of the Fourier coefficients of the harmonic part of $u$ is established.
The novel idea of using holomorphic extension to prove the current complete rigidity result was suggested by OpenAI's ChatGPT.
The suggestion takes as its starting point the same area--level identity. ChatGPT was also used to derive and check individual estimates and to help with the revision and proofreading of the text.



\medskip


\begin{thebibliography}{99}

\bibitem{ABR}
S.~Axler, P.~Bourdon and W.~Ramey,
\href{https://doi.org/10.1007/978-1-4757-8137-3}{\emph{Harmonic Function Theory}},
2nd ed., Graduate Texts in Mathematics, vol.~137, Springer, New York, 2001.

\bibitem{Batchelor}
G.~K.~Batchelor,
\href{https://doi.org/10.1017/S0022112056000123}{On steady laminar flow with closed streamlines at large Reynolds number},
\emph{J. Fluid Mech.} \textbf{1} (1956), 177--190.

\bibitem{BBS}
R.~Berman, B.~Berndtsson and J.~Sj\"ostrand,
\href{https://doi.org/10.1007/s11512-008-0077-x}{A direct approach to Bergman kernel asymptotics for positive line bundles},
\emph{Ark. Mat.} \textbf{46} (2008), 197--217.

\bibitem{BCG}
C.~A.~Buzzi, Y.~R.~Carvalho and A.~Gasull,
\href{https://doi.org/10.1016/j.jde.2021.01.033}{The local period function for Hamiltonian systems with applications},
\emph{J. Differential Equations} \textbf{280} (2021), 590--617.

\bibitem{CVV}
Y.~Colin de Verdi\`ere and J.~Vey,
\href{https://doi.org/10.1016/0040-9383(79)90019-3}{The isochore Morse lemma} (in French),
\emph{Topology} \textbf{18} (1979), 283--293.

\bibitem{Donaldson}
S.~Donaldson,
\href{https://doi.org/10.1093/acprof:oso/9780198526391.001.0001}{\emph{Riemann Surfaces}},
Oxford Graduate Texts in Mathematics, vol.~22, Oxford University Press,
Oxford, 2011.

\bibitem{DE}
T.~D.~Drivas and T.~M.~Elgindi,
\href{https://doi.org/10.4171/EMSS/66}{Singularity formation in the incompressible Euler equation in finite and infinite time},
\emph{EMS Surv. Math. Sci.} \textbf{10} (2023), 1--100.

\bibitem{DEJ}
T.~D.~Drivas, T.~M.~Elgindi and I.-J.~Jeong,
\href{https://doi.org/10.1007/s00222-024-01285-x}{Twisting in Hamiltonian flows and perfect fluids},
\emph{Invent. Math.} \textbf{238} (2024), 331--370.
See also the correction in Appendix~A of
\href{https://arxiv.org/abs/2305.09582v3}{arXiv:2305.09582v3} (2026).

\bibitem{EG}
L.~C.~Evans and R.~F.~Gariepy,
\href{https://doi.org/10.1201/b18333}{\emph{Measure Theory and Fine Properties of Functions}},
revised ed., CRC Press, Boca Raton, FL, 2015.

\bibitem{Gavrilov}
L.~Gavrilov,
\href{https://doi.org/10.1088/0951-7715/10/2/008}{Isochronicity of plane polynomial Hamiltonian systems},
\emph{Nonlinearity} \textbf{10} (1997), 433--448.

\bibitem{Grigoryan}
A.~Grigor'yan,
\href{https://doi.org/10.1090/S0273-0979-99-00776-4}{Analytic and geometric background of recurrence and non-explosion of the Brownian motion on Riemannian manifolds},
\emph{Bull. Amer. Math. Soc. (N.S.)} \textbf{36} (1999), 135--249.

\bibitem{HNST}
A.~Henrot, C.~Nitsch, P.~Salani and C.~Trombetti,
\href{https://doi.org/10.1007/s10957-018-1302-9}{Optimal concavity of the torsion function},
\emph{J. Optim. Theory Appl.} \textbf{178} (2018), 26--35.

\bibitem{HLSZ}
M.~Hitrik, R.~Lascar, J.~Sj\"ostrand and M.~Zerzeri,
\href{https://doi.org/10.5802/aif.3546}{Semiclassical Gevrey operators in the complex domain},
\emph{Ann. Inst. Fourier (Grenoble)} \textbf{73} (2023), 1269--1318.

\bibitem{HS}
M.~Hitrik and M.~Stone,
\href{https://doi.org/10.1007/s13324-022-00702-9}{Asymptotics for Bergman projections with smooth weights: a direct approach},
\emph{Anal. Math. Phys.} \textbf{12} (2022), Paper No.~94, 33~pp.

\bibitem{HormL}
L.~H\"ormander,
\href{https://doi.org/10.1007/BF02391775}{$L^2$ estimates and existence theorems for the $\bar\partial$ operator},
\emph{Acta Math.} \textbf{113} (1965), 89--152.

\bibitem{Koch}
H.~Koch,
\href{https://doi.org/10.1007/s002080200312}{Transport and instability for perfect fluids},
\emph{Math. Ann.} \textbf{323} (2002), 491--523.

\bibitem{ML}
L.~G.~Makar-Limanov,
\href{https://doi.org/10.1007/BF01405053}{Solution of Dirichlet's problem for the equation $\Delta u=-1$ in a convex region},
\emph{Math. Notes} \textbf{9} (1971), 52--53.

\bibitem{MV}
F.~Ma\~nosas and J.~Villadelprat,
\href{https://doi.org/10.1006/jdeq.2001.4036}{Area-preserving normalizations for centers of planar Hamiltonian systems},
\emph{J. Differential Equations} \textbf{179} (2002), 625--646.

\bibitem{MSY}
A.~Morgulis, A.~Shnirelman and V.~Yudovich,
\href{https://doi.org/10.1080/03605300802108016}{Loss of smoothness and inherent instability of 2D inviscid fluid flows},
\emph{Comm. Partial Differential Equations} \textbf{33} (2008), 943--968.

\bibitem{Prandtl}
L. Prandtl, \"Uber Fl\"ussigkeitsbewegung bei sehr kleiner Reibung. 
Verhandlungen des III. Internationalen Mathematiker Kongresses, Heidelberg, 1904, pp. 484--491, Teubner, Leizig. See Gesammelte Abhandlungen II, pp. 575--584 (1905).

\bibitem{Schur}
I.~Schur,
\href{https://doi.org/10.1515/crll.1911.140.1}{Remarks on the theory of bounded bilinear forms with infinitely many variables} (in German),
\emph{J. Reine Angew. Math.} \textbf{140} (1911), 1--28.

\bibitem{Seeley}
R.~T.~Seeley,
\href{https://doi.org/10.2307/2034761}{Extension of $C^\infty$ functions defined in a half space},
\emph{Proc. Amer. Math. Soc.} \textbf{15} (1964), 625--626.

\bibitem{Serrin}
J.~Serrin,
\href{https://doi.org/10.1007/BF00250468}{A symmetry problem in potential theory},
\emph{Arch. Rational Mech. Anal.} \textbf{43} (1971), 304--318.

\bibitem{Taylor}
M.~E.~Taylor,
\href{https://doi.org/10.1007/978-1-4419-7055-8}{\emph{Partial Differential Equations~I: Basic Theory}},
2nd ed., Applied Mathematical Sciences, vol.~115, Springer, New York, 2011.

\bibitem{Wein}
H.~F.~Weinberger,
\href{https://doi.org/10.1007/BF00250469}{Remark on the preceding paper of Serrin},
\emph{Arch. Rational Mech. Anal.} \textbf{43} (1971), 319--320.

\bibitem{Yudovich}
V.~I.~Yudovich,
\href{https://doi.org/10.1063/1.1287066}{On the loss of smoothness of the solutions of the Euler equations and the inherent instability of flows of an ideal fluid},
\emph{Chaos} \textbf{10} (2000), 705--719.

\bibitem{Zoladek}
H.~\.Zo\l{}\k{a}dek,
\href{https://doi.org/10.1007/3-7643-7536-1}{\emph{The Monodromy Group}},
Monografie Matematyczne, vol.~67, Birkh\"auser, Basel, 2006.


\end{thebibliography}
\end{document}